\documentclass[preprint,12pt,3p]{elsarticle}
\usepackage{amssymb}
\usepackage{amsmath,amsthm}
\usepackage{mathrsfs}
\usepackage{hyperref}
\usepackage{cleveref}
\usepackage{needspace}
\usepackage[all,cmtip]{xy}
\usepackage{epsf, graphicx}
\usepackage{latexsym,amsfonts,amsbsy,amssymb}
\usepackage{geometry}
\usepackage{titletoc}
\usepackage{color,xcolor}
\usepackage{rotating}
\usepackage{algorithm}
\usepackage{algorithmic}
\usepackage{amscd}

\makeatletter

\@addtoreset{equation}{section} \makeatother
\newtheorem{theorem}{Theorem}[section]
\newtheorem{lemma}[theorem]{Lemma}

\newtheorem{corollary}[theorem]{Corollary}%[section]
\newtheorem{proposition}[theorem]{Proposition}%[section]
\DeclareMathOperator{\Irr}{Irr}
\DeclareMathOperator{\IBr}{IBr}
\DeclareMathOperator{\Aut}{Aut}
\DeclareMathOperator{\Out}{Out}
\DeclareMathOperator{\Lin}{Lin}
\DeclareMathOperator{\bl}{bl}

\DeclareMathOperator{\St}{St}
\DeclareMathOperator{\Ind}{Ind}
\DeclareMathOperator{\Infl}{Inf}
\DeclareMathOperator{\Res}{Res}
\DeclareMathOperator{\Syl}{Syl}
\DeclareMathOperator{\Irrdz}{dz}

\DeclareMathOperator{\GL}{GL}

\DeclareMathOperator{\SL}{SL}

\newcommand{\HH}{\mathcal H_\ell}
\newcommand{\N}{\mathrm N}
\newcommand{\C}{\mathrm C}
\newcommand{\OO}{\mathrm O}
\newcommand{\Z}{\mathrm Z}
\newcommand{\F}{\mathbb F}
\newcommand{\Q}{\mathbb Q}
\newcommand{\cW}{\mathcal W}

\makeatletter
\def\ps@pprintTitle{%
\let\@oddhead\@empty
\let\@evenhead\@empty
\def\@oddfoot{\reset@font\hfil\thepage\hfil}
\let\@evenfoot\@oddfoot
}
\newcommand{\dedication}[1]{\g@addto@macro\elsauthors{\par\medskip{\normalsize\itshape #1}\par}}
\makeatother

\begin{document}

\begin{frontmatter}
\title{The inductive blockwise Navarro-Alperin weight condition\\
for groups of type \(G_2\)}
\author{Qianhu Zhou}
%\date{\scriptsize School of Mathematics and Statistics, Central China Normal University, Wuhan, 430079, China}

\begin{abstract}
In this paper, using a criterion given by \cite{FFZ2026} recently,
we verify the inductive blockwise Navarro-Alperin weight condition in \cite{FFZ2026} for the simple group \(G_2(q)\) at every prime dividing its order and \(q\geq5\). 
\end{abstract}
\end{frontmatter}
%\begingroup\small\tableofcontents\endgroup
\section{Introduction}\label{sec-introduction}
The blockwise Alperin weight conjecture relates the irreducible Brauer characters in a block of a finite group to characters of normalizers of its local subgroups. Its inductive form imposes compatibility with group automorphisms and with extensions of the group. These requirements make a reduction to finite non-abelian simple groups in \cite{Spath2013}. The \textit{blockwise Navarro-Alperin weight conjecture} adds Galois automorphisms to this correspondence. It is also called the \textit{blockwise Galois Alperin weight conjecture}. Using block isomorphisms of \(\mathcal H\)-triples, \cite{FFZ2026} gives the resulting inductive condition, called as the \textit{inductive BNAW condition}(see \cite[Definition 7.1]{FFZ2026}), and proves a reduction theorem(see \cite[Theorem 1.4]{FFZ2026}). Moreover,  the condition is verified for finite simple groups of Lie type in defining characteristic.

The groups of type \(G_2\) provide a setting in which the additional
Galois requirements can be studied using blocks and weights. \cite{An1994} classifies their weights, and the block and decomposition matrix of \cite{Hiss1989,HissShamash1990,HissShamash1992,Shamash1989,Shamash1992} describe the relevant global and local characters.
Building on these results, \cite{Schulte2016,SchulteThesis2015} establishes the inductive blockwise Alperin weight condition for
\(G_2(q)\). To verify the inductive condition in \cite{FFZ2026}, one must additionally control the combined action of Galois automorphisms and group automorphisms, and choose 
extensions of global and local characters such that twisting linear characters and induced blocks agree.

In this paper, we prove the following results.
\begin{theorem}\label{thm-target}
Let \(q\geq5\) be a prime power and  \(\ell\) any prime dividing
\(|G_2(q)|\). Then \(G_2(q)\) satisfies the inductive blockwise
Navarro-Alperin weight condition at \(\ell\).
\end{theorem}

The structure of this paper is as follows. 
Section~\ref{section3} fixes general notation and recalls the form of the criterion used in the cyclic outer automorphism case. Section~\ref{sec-general} gives some results of the character extensions and block inductions. For example, for real-valued characters and blocks with cyclic defect group, and so on.
In Section \ref{sec 3}, we gives some conventions of $G_2(q)$ and the unresolved cases.  Section~\ref{sec-two} treats the cases for the primes $2$ and $3$, and Section~\ref{sec-modules} discusses the case for primes \(5\leq \ell\) dividing $q-1$. Sections~\ref{sec-principal} and~\ref{sec-toral} handle principal and non-principal blocks at primes \(5\leq\ell\) dividing \(q+1\).
In the Section ~\ref{sec-conclusion}, we complete the proof of Theorem \ref{thm-target}.

\section{Notation and a criterion of the inductive BNAW condition}\label{section3}
\subsection{General notation}\label{sec 2.1}
Let $S$ be a finite group, $\ell$ a prime dividing $|S|$ and $B$ a $\ell$-block of $S$. We write $\IBr_\ell(B)$ for the set of irreducible $\ell$-Brauer characters $\eta\in\IBr_\ell(S)$ such that $\eta$ belongs to $B$, 
and write \(l(B)\) for the number of  Brauer characters belonging to $B$. Similarly, writing $\Irr(S)$ for the set of ordinary characters. For any $\chi\in\Irr(S)$, we write $\chi^\circ$ for the restriction of \(\chi\) to the set of all \(\ell'\)-elements of \(S\). $\chi\in\Irr(S)$ is said to have \textit{$\ell$-defect zero} if $\chi(1)_\ell=|S|_\ell$. Write $\Irrdz_\ell(S)$ for the set of $\ell$-defect zero characters of $S$. 

An \textit{\(\ell\)-weight} of \(S\) is a pair \((Q,\varphi)\), where \(Q\) is an \(\ell\)-subgroup and \(\varphi\in\Irrdz_\ell(\N_S(Q)/Q)\). By \cite[Lemma 2.1]{FFZ}, 
We regard $\varphi$ as a Brauer character of $\mathrm{N}_G(Q)$, and still denote it by $\varphi$. In the following, when mentioning a weight, we often mean this version.  Write $\bl(\varphi)$ for the block of \(\N_S(Q)\) containing \(\varphi\). 
The $\ell$-weight $(Q,\varphi)$ is said to belongs to an $\ell$-block \(B\) of $S$ if the block induction \(\bl(\varphi)^S\) is equal to \(B\). Clearly, there is the $S$-conjugate action on $B$-weights of $S$, and we write $\cW_\ell(B)$ for the set of $S$-conjugate classes $[Q,\varphi]$ of these $B$-weights. Write $\cW_{\ell}(S)$ for the disjoint union of all $\cW_\ell(B)$.

Fix a sufficiently large \(\ell\)-modular system \((\mathcal{K},\mathcal{O},F)\). On $\ell$-Brauer characters, the group \(\HH\) acts through automorphisms of the residue field $F$, then through powers of the \(\ell\)-power map on roots of unity of order prime to \(\ell\). For module arguments, we extend the residue field to \(k=\overline{\F}_\ell\). For ordinary characters, we use the compatible cyclotomic action specified in \cite[Sections~1-2]{FFZ2026}. In particular, a representation  over \(\Q_\ell\) affords an \(\HH\)-invariant character. 

Write $\Aut(S)$ for the automorphism group of $S$.  For any \(a=(\sigma,\alpha)\in\HH\times\Aut(S)\), and for any subgroup \(H\le S\) and \(\chi\in \IBr_\ell(H)\sqcup\Irr(H)\), we define \(H^a=H^\alpha\) and \(\chi^a\in \IBr_\ell(H^a)\sqcup\Irr(H^a)\) by 
\(\chi^a(h)=\chi(h^{\alpha^{-1}})^\sigma\) for any 
$h\in H^a$. The group \(\HH\times\Aut(S)\) acts on the set of $\ell$-weights \((Q,\varphi)\) of $S$ by  \(\alpha\) sending  $Q$ to $Q^\alpha$ and transports the weight character \(\varphi\) along the induced isomorphism 
\(\N_S(Q)/Q\rightarrow\N_S(Q^\alpha)/Q^\alpha\), while \(\sigma\) acts on the resulting character. The $\sigma$-action on weight characters commutes with $S$-conjugate action, and then induces an action on \(\cW_\ell(B)\).  Write $\chi^{\HH}$ for the $\HH$-orbit of $\chi$ and  $\Aut(S)_{\chi^{\HH}}=\{\alpha\in\Aut(S)\mid \chi^\alpha\in \chi^{\HH}\}$ for the stabilizer of $\chi^{\HH}$ in $\Aut(S)$.

Let a group $A$ acts on a finite set $X$, and write \(A_x\) for the stabilizer of \(x\in X\) in $A$. Then  $x$ is said to be 
\textit{$A$-invariant} if $A_x=A$. Moreover, if  $A$ acts (from the right) on the sets $X$ and $Y$, then a map $f:X\longrightarrow Y$ is said to be \textit{$A$-equivalent} if $f(x)^a=f(x^a)$ for any $x\in X$ and $a\in A$.

\subsection{The technical criterion in the cyclic outer automorphism case} 
With these notations as above, we state a technical criterion of the inductive BNAW condition  from \cite[Proposition 9.1]{FFZ2026}.
Now we only state a its simplified version that implies this inductive condition for simple groups with trivial Schur multiplier and cyclic outer automorphism group.
\begin{proposition}[{\cite[Proposition 9.1]{FFZ2026}}]\label{criterion}
Let $S$ be a finite non-abelian simple group with trivial Schur multiplier and cyclic outer automorphism group. 
Assume that there exists an, $(\HH\times\Aut(S))$-equivalent,
block-preserving bijection
\begin{equation}\label{condition 2.1}
 \Omega:\IBr_\ell(S)\longrightarrow\cW_\ell(S).
\end{equation}
For $\eta\in\IBr_\ell(S)$, choose $[Q,\varphi]=\Omega(\eta)$.
Assume that there are finite groups $A$, $\widetilde A$ such that $S\unlhd\widetilde A$ and  $S\C_{\widetilde A}(S)\leq A\unlhd \widetilde A$, and that under the conjugation homomorphism $\widetilde A\to\Aut(S)$, we have
\[
\widetilde A/\C_{\widetilde A}(S)\cong\Aut(S)_{\eta^{\HH}},\quad A/\C_{\widetilde A}(S)\cong\Aut(S)_\eta,\quad \C_{\widetilde A}(S)=\Z(A).
\]
Assume that $\eta$ and $\varphi$ have extensions $\widehat\eta\in\IBr_\ell(A)$ and 
$\widehat\varphi\in\IBr_\ell(\N_A(Q))$ lying over the same character of $\Z(A)$, respectively, such that, for every \(S\leq J\leq A\), we have
\begin{equation}\label{eq-ffz-block}
 \bl(\widehat\varphi|_{\N_J(Q)})^J
   =\bl(\widehat\eta|_J),
\end{equation}
and for every \(a\in(\HH\times\N_{\widetilde A}(Q))_{\varphi}\), $\widehat\eta^a=\mu_a\widehat\eta$ and $\widehat\varphi^a=\mu'_a\widehat\varphi$, where $\mu_a$ and $\mu_a'$ are linear Brauer characters of $A/S\cong \N_A(Q)/\N_S(Q)$, we have
\begin{equation}\label{eq-ffz-twist}
 \mu_a=\mu'_a.
\end{equation}
Then $S$ satisfies the inductive BNAW condition at the prime $\ell$.
\end{proposition}

%In the above Proposition, when the character $\eta$ belongs to an block $B$ of $S$ in \eqref{condition 2.1}-\eqref{eq-ffz-twist}, for the sake of convenience, we call that \textit{they satisfy conditions \eqref{condition 2.1}-\eqref{eq-ffz-twist}}.

We next give a reduction theorem for the above proposition.
\begin{theorem}\label{intermediate-group argument}
Let $S$ be a non-abelian simple group with trivial Schur multiplier and cyclic outer automorphism group. Let $A$ be a group with $S\unlhd A\le\Aut(S)$, and write $A_1/S$ for the Hall $\ell'$-subgroup of $A/S$. Assume that the bijection \eqref{condition 2.1} exists, and that for $\eta\in\IBr_\ell(S)$ and $[Q,\varphi]=\Omega(\eta)$, $\eta$ and $\varphi$ extend respectively to $A$ and $\N_{A}(Q)$. If condition \eqref{eq-ffz-block} and \eqref{eq-ffz-twist} hold for \(A_1\) and all $a\in(\HH\times\N_{\widetilde A}(Q))_{\varphi}$, then Proposition \ref{criterion} holds.
\end{theorem}
\begin{proof}
Since \(\eta\in\IBr_\ell(S)\) and $[Q,\varphi]=\Omega(\eta)$, $\bl(\varphi)^S=\bl(\eta)$ by the  bijection \eqref{condition 2.1}. 
Note that $S\unlhd A\leq \Aut(S)$, so it is clear that $A/S\cong\N_A(Q)/\N_S(Q)$ is cyclic. We choose $A=\Aut(S)_\eta$ and $\widetilde A=\Aut(S)_{\eta^{\HH}}$, then required group structures are satisfied. In addition,  $\eta$ and $\varphi$ extend respectively to $\widehat{\eta} \in\IBr_\ell(A)$ and $\widehat{\varphi} \in\IBr_\ell(\N_{A}(Q))$. Note that $\bl(\widehat{\varphi}|_{\N_{A_1}(Q)})^{A_1}=\bl(\widehat{\eta}|_{A_1})$ and $A_1/S$ is an $\ell'$-group. Also, $A_1=S\N_{A_1}(Q)$ and $\N_S(Q)=S\cap \N_{A_1}(Q)$.
Moreover, any defect group \(R\) of the block $\bl(\varphi)$ contains \(Q\) and $\C_{A_1}(R)\leq\C_{A_1}(Q)\leq\N_{A_1}(Q)$. 

Let $J_1=J\cap A_1$. Then by assumption for $A_1$ and together with \cite[Lemma 2.4]{KS2015}, we obtain $\bl(\widehat{\varphi}|_{\N_{J_1}(Q)})^{J_1}=\bl(\widehat{\eta}|_{J_1})$.
Since $\N_{J}(Q)/\N_{J_1}(Q)$ is an $\ell$-group,
$\bl(\widehat\varphi|_{\N_J(Q)})$ is the unique block  of $\N_J(Q)$
covering $\bl(\widehat\varphi|_{\N_{J_1}(Q)})$. Together with \cite[Lemma 2.3]{KS2015},  $\bl(\widehat\varphi|_{\N_J(Q)})^{J}$ covers $\bl(\widehat\eta|_{J_1})=\bl(\widehat\varphi|_{\N_{J_1}(Q)})^{J_1}$, and then $\bl(\widehat\varphi|_{\N_J(Q)})^{J}=\bl(\widehat\eta|_{J})$ because $J/J_1$ is an $\ell$-group. 

Finally, note that $\N_{A_1}(Q)/\N_S(Q)\cong A_1/S$ is the Hall $\ell'$-subgroup of  $\N_A(Q)/\N_S(Q)\cong A/S$.
By assumption for $A_1$, the linear characters $\mu_a$ and $\mu'_a$ coincide on the Hall $\ell'$-subgroup $\N_{A_1}(Q)/\N_S(Q)$. Since $A/S$ is cyclic and $|A:A_1|$ is an $\ell$-number, so restrictions of  $\mu_a$ and $\mu'_a$ to the corresponding Hall $\ell'$-subgroups are injective. Therefore, $\mu_a=\mu'_a$. We are done.
\end{proof}

\section{The criterion of character extensions and  block inductions}\label{sec-general}
In the section, we will gives some methods for distinguishing conditions \eqref{eq-ffz-block} and  \eqref{eq-ffz-twist} under some certain cases.
\subsection{Covering blocks and real-valued characters}
Let \(X\unlhd Y\). We write \(\Lin(Y/X)\) for the linear character group of \(Y/X\). 

\begin{lemma}\label{lem-block-twists}
Let \(X\unlhd Y\) and \(Y/X\) be cyclic of order prime to \(\ell\).
If \(b\) is a \(Y\)-invariant block of \(X\), then  \(\Lin(Y/X)\) acts transitively on the blocks of \(Y\) covering \(b\). Moreover, if a \(Y\)-invariant \(\theta\in\IBr_\ell(b)\) extends to \(Y\), then each block of \(Y\) covering \(b\) contains an extension of  
\(\theta\).
\end{lemma}
\begin{proof}
Consider the \(Y/X\)-graded \(k\)-algebra \(kYb\) with identity component \((kYb)_1=kXb\). The character group \(\Lin(Y/X)\) acts on $kYb$ by \(\lambda\cdot a=\lambda(g)a\), where $\lambda\in\Lin(Y/X)$
and \(a\in (kYb)_g\) for \(g\in Y/X\). Clearly, the fixed-point subalgebra under this action is \(kXb\).

Let \(\mathcal{B}\) be the set of primitive central idempotents of $kYb$. Then the action of \(\Lin(Y/X)\) permutes \(\mathcal{B}\). Suppose that the action of \(\Lin(Y/X)\) on \(\mathcal{B}\) has at least two distinct orbits \(\mathcal{O}_1\) and \(\mathcal{O}_2\). Define \(e_i= \sum_{e\in\mathcal{O}_i} e\) for \(i=1,2\). Then \(e_1,e_2\) are non-zero orthogonal central idempotents of $kYb$.
For any \(\lambda\in\Lin(Y/X)\), we consider the action of $\lambda$ on $Y$ by mapping $g$ to $\lambda(gX)^{-1}g$. Then we obtain that $\lambda\cdot e_i=e_i$ or $\lambda\cdot e_i=e_i^{-1}$.
In either case, we have \(e_i\in kXb\). But \(kXb\) is a block algebra, so it has no non-trivial central idempotents. This contradiction implies that \(\Lin(Y/X)\) acts transitively on \(\mathcal{B}\). 

Suppose  that \(\widehat\theta\in\IBr_\ell(Y)\) is an extension of \(\theta\). For each \(\lambda\in\Lin(Y/X)\), each \(\lambda\otimes\widehat\theta\) is also an extension of \(\theta\). The block containing \(\lambda\otimes\widehat\theta\) is \(\lambda\cdot \bl(\widehat\theta)\). By transitivity, every block of $Y$ covering $b$ contains an extension of \(\theta\).
We are done.
\end{proof}

\begin{lemma}\label{lem-real}
Let $S$ be a non-abelian simple group with trivial Schur multiplier and cyclic outer automorphism group. Let \(\mathcal{U}\) be an \((\HH\times \Aut(S))\)-invariant union of \(\ell\)-blocks of \(S\). Assume that there exists an \((\HH\times\Aut(S))\)-equivalent, block-preserving bijection
\[
\Omega_{\mathcal{U}}:\IBr_\ell(\mathcal{U})\longrightarrow \cW_\ell(\mathcal{U}).
\]
Let \(\eta\in\IBr_\ell(\mathcal{U})\) and 
\([Q,\varphi]=\Omega_{\mathcal{U}}(\eta)\), and write $A=\Aut(S)_\eta$. 
If \(\eta\) and \(\varphi\) are real-valued, and \(\IBr_\ell(A/S)\) has odd order, then extensions of \(\eta\) and \(\varphi\) satisfying conditions \eqref{eq-ffz-block} and \eqref{eq-ffz-twist} exist. In particular, when \(\ell=2\) or \(A/S\) has odd order.  
\end{lemma}
\begin{proof}
Let \(\theta\in\IBr_\ell(S)\) be \(A\)-invariant and real-valued. Since \(A/S\) is cyclic, choose any extension \(\widehat\theta\) of \(\theta\) to \(A\). Write \(\overline{\widehat\theta} = \nu\widehat\theta\) for some \(\nu\in\IBr_\ell(A/S)\). 
An extension \(\lambda\widehat\theta\) for \(\lambda\in\IBr_\ell(A/S)\) is real-valued if and only if
\(\overline{\lambda\widehat\theta} = \lambda\widehat\theta
\Longleftrightarrow \lambda^2 = \nu.\)
By assumption, \(\IBr_\ell(A/S)\) has odd order, so the squaring map \(\lambda\mapsto\lambda^2\) is a bijection on \(\IBr_\ell(A/S)\). 
Thus there exists a unique \(\lambda_0\in\IBr_\ell(A/S)\) with \(\lambda_0^2=\nu\), giving a unique real-valued extension \(\lambda_0\widehat\theta\). This uniqueness implies the real-valued extension is  $(\HH\times \Aut(S))_\theta$-invariant.

For \(\eta\) and \(\varphi\), by the above paragraph, we choose their unique real-valued extensions \(\widehat\eta\in\IBr_\ell(A)\) and \(\widehat\varphi\in\IBr_\ell(\N_A(Q))\). They are \((\HH\times \N_{\widetilde A}(Q))_\varphi\)-invariant, so the condition \eqref{eq-ffz-twist} is trivial.
For the Hall \(\ell'\)-subgroup \(A_1/S\) of \(A/S\), 
both blocks $\bl(\widehat\eta|_{A_1})$ and $\bl(\widehat\varphi|_{\N_{A_1}(Q)})^{A_1}$  cover \(\bl(\eta)\),  and they are real. By Lemma~\ref{lem-block-twists}, \(\bl(\widehat\varphi|_{\N_{A_1}(Q)})^{A_1}=\lambda\cdot\bl(\widehat\eta|_{A_1})\) for a linear
character $\lambda$ with odd order. Taking complex conjugate gives
\(\lambda^2\cdot\bl(\widehat\eta|_{A_1})=\bl(\widehat\eta|_{A_1})\). Note that an odd-order cyclic group is generated by the square
of any generator, so \(\lambda\cdot\bl(\widehat\eta|_{A_1})=\bl(\widehat\eta|_{A_1})\). Therefore, \(\bl(\widehat\eta|_{A_1})=\bl(\widehat\varphi|_{\N_{A_1}(Q)})^{A_1}\). By Theorem \ref{intermediate-group argument}, the condition \eqref{eq-ffz-block} holds.
\end{proof}

The following result is an important lemma for the extension of modular characters from ordinary characters to real-valued ones.
Let $d_{\chi\eta}$ denote the coefficient of $\eta$ as a constituent of $\chi^\circ$, i.e., the decomposition number.
Let $K$ be a Galois automorphism group or a group with Galois and group automorphisms.
\begin{lemma}\label{lem-parity}
Let $\ell$ be odd, $S\unlhd A$, and $A/S$ cyclic.
Let $\eta\in\IBr_\ell(S)$ be $A$-invariant and real-valued.
Assume that $K$ fixes $\eta$, normalizes $A$, commutes with complex conjugation, and that fixes every character in $\IBr_\ell(A/S)$ with $2$-power order. If an $A$-invariant $\chi\in\Irr(S)$ has a $K$-invariant extension to $A$ and $d_{\chi\eta}$ is odd, then $\eta$ has a $K$-invariant extension to $A$.
\end{lemma}
\begin{proof}
By our assumptions, we write $X=\IBr_\ell(A/S)=X_2 \times X_{2'}$. Let $A_1/S$ be the Hall subgroup of $A/S$ of odd order. By the first paragraph of Lemma \ref{lem-real}, $\eta$ has a unique real-valued extension $\eta_1$ to $A_1$ which is fixed by $K$. 
We take any extension of $\eta$ to $A$. Since $X_{2'} \to \IBr_\ell(A_1/S)$ is an isomorphism, we may twist this extension by a unique linear character of odd order,  so $\eta|_{A_1}=\eta_1$. 
Denote the adjusted extension by $\xi$. Let
$$
E=\{\lambda\xi \mid \lambda\in X_2\}\  \text{and}\ 
\pi(\lambda_2\lambda_1\xi) = \lambda_2\xi,
$$
where $\lambda_2\in X_2$, $\lambda_1\in X_{2'}$ and $\pi$ is a map.
Then $E$ is exactly the set of extensions restricting to $\eta_1$, and it is $K$-invariant. So $\xi^a = \mu_a\xi$ with $\mu_a\in X_2$ and $a\in K$. Since $K$ fixes every character in $X_2$, each $a$ acts on $E$ transitively by $\mu_a$. Moreover, $K$ preserves the character group of odd order, so $\pi$ is $K$-equivalent.

Take the $K$-invariant ordinary extension $\chi\in\Irr(A)$ from our assumptions. By Clifford theory, the irreducible constituents of $\chi^\circ$ lying over $\eta$ are all extensions of $\eta$ to $A$, and each constituent restricts to $\eta$ once, so the total  multiplicity is the odd integer $d_{\chi\eta}$. Also, the set obtained by via $\pi$ remains $K$-invariant, and its total multiplicity is still odd. If there exist some $\mu_a\ne1$, then every $a$-orbit on $E$ has even length, which is equal to the order if  $\mu_a$. This is a contradiction. Therefore,  $\xi$ is fixed by $K$. We are done.

\end{proof}

\subsection{The criterion for cyclic blocks}\label{sec-cyclic}
In the subsection, we give a criterion for cyclic blocks in some special simple group.
\begin{proposition}\label{prop-cyclic}
Let $S$ be a non-abelian simple group with trivial Schur multiplier and cyclic outer automorphism group. Assume that $B$ is an $\ell$-blocks of $S$ with cyclic defect group. Then there exists an 
$(\HH\times \Aut(S))_B$-equivalent bijection 
\[
\Omega_B:\IBr_\ell(B)\longrightarrow \cW_\ell(B).
\]
Moreover, every $\eta\in\IBr_\ell(B)$ and $[Q,\varphi]=\Omega_B(\eta)$ satisfy conditions \eqref{eq-ffz-block} and \eqref{eq-ffz-twist}.
\end{proposition}

\begin{proof}
Let $B$ be an $\ell$-block of $S$ with non-trivial cyclic defect group $D$, and let $b$ denote its Brauer correspondent in $\mathrm N_S(D)$. By \cite[Lemmas~4.1 and 4.5]{KS2016}, there exists a bijection
\[
\Pi_{B,D}:\IBr_\ell(B)\longrightarrow\IBr_\ell(b).
\]
More precisely, if $\eta\in\IBr_\ell(B)$ and $V$ is a simple $kS$-module affording $\eta$, then $\Pi_{B,D}(\eta)\in\IBr_\ell(\mathrm N_S(D))$ is afforded by the head of the Green correspondent of $V$.

Arguing as in the proofs of \cite[Lemmas 10.1 and 10.2]{FFZ}, the bijection $\Pi_{B,D}$ commutes with the action of $(\HH\times \Aut(S))_{B,D}$ and with tensoring by linear characters. 
Let $a\in \HH\times\Aut(S)$, and write $B'=B^a$. Then Green correspondence for $B'$ gives an bijection satisfying the same equivalent property.

Since $D$ is cyclic, \cite[Lemma 2.3]{Schulte2016} implies that the radical $\ell$-subgroup occurring in any $B$-weight is $S$-conjugate to $D$.
Therefore, for each $\eta\in\IBr_\ell(B)$, we define
\[
\Omega(\eta)=[D,\Pi_{B,D}(\eta)],
\]
the $S$-conjugacy class of the pair $(D,\Pi_{B,D}(\eta))$. Then as in \cite{KS2016},  $\Omega(\eta)=[D,\Pi_{B,D}(\eta)]\in\cW_\ell(B)$. Extending this definition to all cyclic $\ell$-blocks of $S$. By construction, $\Omega$ is an $(\HH\times\Aut(S))$-equivalent, cyclic block-preserving bijection between $\IBr_\ell(S)$ and $\cW_\ell(S)/S$. Thus condition \eqref{condition 2.1} holds.

Note that $\Aut(S)=S\rtimes \Out(S)$ and $\Out(S)$ is cyclic.
Fix $\eta\in\IBr_\ell(B)$ and let $A=\Aut(S)_\eta$. Clearly, $\eta$ extends to $A$(see also \cite[Lemma 3.4]{KS2016}), and we choose its an extension $\widehat\eta$. Let $A_1/S$ be the unique Hall $\ell'$-subgroup of $A/S$, and write $\eta_1=\widehat\eta|_{A_1}$.
By \cite[Lemma 4.4]{KS2016}, the block $B_1:=\bl(\eta_1)$ of $A_1$ covers $B$ and has defect group $D$, and the associated Green correspondence  gives $\varphi_1:=\Pi_{B_1,D}(\eta_1)$, which is an extension of $\varphi:=\Pi_{B,D}(\eta)$.

Since $\widehat\eta$ is $\N_A(D)$-invariant, the restriction $\eta_1$ is also $\N_A(D)$-invariant by uniqueness of the Hall $\ell'$-subgroup $A_1/S$. By the equivalence of $\Pi_{B_1,D}$, $\varphi_1$ is $\N_A(D)$-invariant. Also, note that $\N_A(D)/\N_{A_1}(D)$ is a cyclic $\ell$-group, so $\varphi_1$ extends to $\N_A(D)$. Then the Brauer correspondence yields $\bl(\varphi_1)^{A_1}=\bl(\eta_1)$. 

Let $\widetilde A:=\Aut(S)_{\eta^{\HH}}$. Take $a\in (\HH\times \N_{\widetilde A}(D))_\varphi$.
Tensor compatibility of $\Pi$ gives
\[
\varphi_1^a
=\Pi_{B_1^a,D}(\eta_1^a)
=(\mu_a|_{\N_{A_1}(D)})\varphi_1,
\]
where $\Pi$ is transported to the appropriate block if needed.
Clearly, $\N_{A_1}(D)/\N_S(D)\cong A_1/S$, which is the Hall $\ell'$-subgroup of  $\N_A(D)/\N_S(D)\cong A/S$.
It follows that the linear characters $\mu_a$ and $\mu'_a$ coincide on this Hall $\ell'$-subgroup. By Theorem \ref{intermediate-group argument}, conditions \eqref{condition 2.1}-\eqref{eq-ffz-twist} hold.

Finally, for the case $D=1$, we use the identity map $\eta\mapsto [1,\eta]$ for the bijection, and trivial extensions for the characters. All required conditions are immediate in this case.
\end{proof}

%Now take any group $J$ with $S\le J\le A$. Write $J_1=J\cap A_1$. The above construction can also be implemented at $J_1$. Together with Lemma \ref{intermediate-group argument}, we obtain condition \eqref{eq-ffz-block} for $J$. Also, $A/S$ is cyclic and $|A:A_1|$ is an $\ell$-number, so restriction of the linear Brauer characters $\mu_a$ and $\mu'_a$ to the corresponding subgroups are injective. Therefore, $\mu_a$ and $\mu'_a$ coincide on $\N_A(D)/\N_S(D)$, which is exactly the requirement of condition \eqref{eq-ffz-twist}.

\subsection{A criterion associated to the Brauer homomorphism}
Let $S$ be a finite group and $k$ a field of prime characteristic $\ell$. Let $V$ be a $kS$-module. For $D \leq S$, let $V^D$ denote the subspace of $V$ consisting of those vectors fixed by every element of $D$. Given $R \leq D$, we define the \textit{relative trace map} $\operatorname{Tr}_R^D : V^R \to V^D$ by
$\operatorname{Tr}_R^D(v) = \sum_{i=1}^m g_iv$
where $g_1,\dots,g_m$ is a transversal for the right cosets of $R$ in $D$. The \textit{Brauer quotient} of $V$ with respect to $D$ is
\[
V(D) = V^D \big/ \sum_{R<D} \operatorname{Tr}_R^D(V^R).
\]
The \textit{Brauer homomorphism} with respect to $D$ is the quotient map $V^D \to V(D)$. An easy calculation shows that both $V^D$ and $\sum_{R<D}\operatorname{Tr}_R^D(V^R)$ are $\N_S(D)$-invariant, and so $V(D)$ is a $k\N_S(D)/D$-module.

Note that the homomorphism $V\mapsto V(D)$ for an $\ell$-subgroup $D$ commutes with group automorphisms. That is, if $\alpha\in\Aut(S)$ and $V$ is a $kS$-module, then $({ }^\alpha V)({ }^\alpha D)\cong { }^\alpha(V(D))$. Similarly, the action of $\HH$ also commutes with the Brauer homomorphism.

\begin{proposition}\label{lem-brauer}
Let $S$ be a non-abelian simple group with trivial Schur multiplier and cyclic outer automorphism group. Let \(\mathcal{U}\) be an \((\HH\times \Aut(S))\)-invariant union of \(\ell\)-blocks of \(S\).
Assume that for each \(\ell\)-block \(B\in\mathcal{U}\) with defect group $D$, every simple $kB$-module $V$ has trivial source and vertex $D$, and that \(V(D)\) is simple, and that \(V\mapsto [D,V(D)]\) gives a bijection
\[
\IBr_\ell(B)\longrightarrow \cW_\ell(B).
\]
Then all \(\ell\)-blocks in \(\mathcal{U}\) satisfy  conditions \eqref{eq-ffz-block} and \eqref{eq-ffz-twist}.
\end{proposition}
\begin{proof}
The above descriptions give the $(\HH\times\operatorname{Aut}(S))$-equivalence of the Brauer homomorphism on $kS$-modules. Moreover, Green correspondence and Brauer's first main theorem preserve blocks and defect groups under taking $S$-automorphisms,  Galois action  and the actions of Frobenius automorphism because these maps permute $\ell$-subgroups and respect inclusion of corresponding normalizers. 

Fix $B\in\mathcal{U}$, a simple $kB$-module $V$, and let $\eta\in\IBr_\ell(B)$ be afforded by $V$. By our assumptions, $V$ has trivial source, the vertex $D$, and $V(D)$ is a $k\N_S(D)$-simple. Write $\varphi\in\IBr_\ell(\N_S(D))$ for the Brauer character affording by $V(D)$. Our assumption shows that $[D,\varphi]\in\cW_\ell(B)$ corresponds uniquely to $\eta$.

Let $A$ be a group with $S\unlhd A\leq\Aut(S)$ and stabilizing $V$, and let $A_1/S\le A/S$ be the Hall $\ell'$-subgroup.  Since $S$ has trivial Schur multiplier and $\Out(S)$ is cyclic, $V$ extends to a $kA$-module. Equivalently, $\eta$ extends to $A$. Choose its an extension $\widehat V$, and write $V_1:=\Res_{A_1}^{A}(\widehat V)$, which then is a simple $kA_1$-module and an extension of $V$. Write $\widehat\eta$ and $\eta_1:=\widehat\eta|_{A_1}$  for the corresponding Brauer characters are afford by these module. 

Now, we claim that  $V_1$ is an $\ell$-permutation $kA_1$-module with 
the vertex $D$. Since $|A_1:S|$ is prime to $\ell$, a Sylow $\ell$-subgroup of $A_1$ is contained in $S$. Since $V$ has trivial-source, its restriction to any $\ell$-subgroup of $S$ is a permutation $kS$-module. Therefore, $\Res^{A_1}_P(V_1)=\Res^S_P(V)$ is a permutation module for every $\ell$-subgroup $P\le A_1$, and then  $V_1$ itself is an $\ell$-permutation $kA_1$-module. On the other hand, by Mackey formula, $\Res_S^{A_1}(\Ind_S^{A_1}(V))$ is isomorphic to $\bigoplus_{a\in A_1/S} {}^a V$. Since $|A_1:S|$ is an $\ell'$-number, the extension $V_1$ is a direct summand of $\Ind_S^{A_1}(V)$. The vertex of an induced module is conjugate to a vertex of the source module, so a vertex of $V_1$ is contained in an $A_1$-conjugate of $D$. Restricting to $S$, the vertex of $\Res^{A_1}_S(V_1)=V$ is exactly $D$, so the vertex of $V_1$ cannot be strictly smaller. Therefore, $D$ is also a vertex of $V_1$, as claimed.

Define $W_1:=V_1(D)$, the Brauer quotient of $V_1$ at $D$. By definition of Brauer quotient,
\[
\Res^{\N_{A_1}(D)}_{\N_S(D)} (W_1)=V(D).
\]
Suppose that $U\le W_1$ is a non-zero proper $k\N_{A_1}(D)$-submodule. Then its restriction to $\N_S(D)$ is a non-zero proper submodule of $V(D)$. However, $V(D)$ is simple by assumption. This contradiction shows that $W_1$ is a simple $k\N_{A_1}(D)$-module. Write $\varphi_1\in\IBr_\ell(\N_{A_1}(D))$ for the affording Brauer character, then it is an extension of $\varphi\in\IBr_\ell(\N_S(D))$.
 
Note that the $kA_1$-block containing  $V_1$ covers the $kS$-block $B$, and that the index $|A_1:S|$ is an $\ell'$-number. So the unique block $B_1$ of $A_1$ containing $V_1$ has defect group $D$. 
By \cite[Theorem~2.2]{Wildon2009}, $W_1=V_1(D)$, regarded as an
$k\N_{A_1}(D)$-module, is the Green correspondent of $V_1$ with vertex $D$. By Brauer's first main theorem for $A_1$, $W_1$ lies in the Brauer correspondent block of $B_1$ in $\N_{A_1}(D)$, which is exactly the block containing $W_1$. This gives 
\[
\bl(\varphi_1)^{A_1}=\bl(\eta_1).
\]

Since $V_1=\Res^A_{A_1}(\widehat V)$, for any $g\in\N_A(D)$, the conjugate module $^g V_1\cong V_1$ as a $kA_1$-module. The Brauer homomorphism commutes with $g$-conjugation, so 
${}^g W_1 = {}^g\big(V_1(D)\big) \cong (^g V_1)(^g D) = (^g V_1)(D) \cong V_1(D)=W_1$. Thus $W_1$ is $\N_A(D)$-invariant. Equivalently,  $\varphi_1$ is $\N_A(D)$-invariant. Note that $\N_A(D)/\N_{A_1}(D)$  is a cyclic $\ell$-group by our assumption. So $\varphi_1$ extends to $\widehat\varphi\in\IBr_\ell(\N_A(D))$. 

Let $\lambda$ be a linear Brauer character of $A_1$, afforded by the one-dimensional $kA_1$-module $I$, which is trivial on $D$. It is clear that tensoring with $I$ commutes with taking $D$-fixed points and the trace map $\operatorname{Tr}$. Therefore, we obtain
$(I\otimes V_1)(D) =\Res^{A_1}_{\N_{A_1}(D)}(I)\otimes V_1(D)$.
Equivalently,  $\lambda\otimes\eta_1$ corresponds to $\lambda|_{\N_{A_1}(D)}\otimes\varphi_1$. 

Together with Theorem \ref{intermediate-group argument}, the conditions \eqref{eq-ffz-block} and \eqref{eq-ffz-twist} hold for the chosen block $B$. 
Finally, since $\mathcal{U}$ is an $(\HH\times\Aut(S))$-invariant union of some blocks, the above argument applies to every block $B\in\mathcal{U}$. This completes the proof.
\end{proof}

\section{Some conventions of \texorpdfstring{$G_2(q)$}{G2(q)} and the remaining cases}\label{sec 3}
For now on, we let $S=G_2(q)$ with \(q=p^f\), where \(p\) is a prime. Then the order of $S$ is
\[
 |S|=q^6(q^2-1)^2(q^4+q^2+1)=q^6(q-1)^2(q+1)^2\Phi_3(q)\Phi_6(q).
\]
For \(q\geq5\), \(S\) is simple with trivial Schur multiplier and cyclic outer automorphism group.
We identify $S$  with its inner automorphism group.
More precisely(see \cite[Section~4.1]{Schulte2016}),
\[
 \Aut(S)=
 \begin{cases}
 S\rtimes\langle F_p\rangle,&p\ne3,\quad |F_p|=f,\\
S\rtimes\langle\Gamma\rangle,&p=3,\quad|\Gamma|=2f,\quad\Gamma^2=F_3.
 \end{cases}
\]
Here, \(\Gamma\) is the exceptional graph-field automorphism.

The defining-characteristic case \(\ell=p\) follows from
\cite[Theorem~1.6]{FFZ2026}. If \(\ell\geq5\) divides \(\Phi_3(q)\Phi_6(q)\), then the relevant Sylow $\ell$-subgroup is cyclic, and thus we can apply \cite[Corollary~9.2]{FFZ2026}.
The remaining cases have \(\ell\ne p\), and the following
families:
\[
 \ell=2,\quad \ell=3,\quad
 \ell\geq5\ \text{and}\ \ell\mid(q-1),\quad
 \ell\geq5\ \text{and}\ \ell\mid(q+1).
\]
We will handle the remaining cases separately in Sections \ref{sec-two}-\ref{sec-toral}.

For \(\eta\in\IBr_\ell(S)\), we choose $[Q,\varphi]=\Omega(\eta)$ and $A=\Aut(S)_\eta$. Then it is clear that $A/S=\N_A(Q)/\N_S(Q)$ is cyclic and that the conditions related to $\Z(A)$ in Proposition \ref{criterion}  are automatic because \(\C_{\Aut(S)}(S)=1\).
Moreover, we choose $\widetilde A=\Aut(S)_{\eta^{\HH}}$, and write 
$K=(\HH\times\N_{\widetilde A}(Q))_\varphi$. Then
under the condition \eqref{condition 2.1} is satisfied, we only need to verify that the conditions \eqref{eq-ffz-block} and \eqref{eq-ffz-twist}.
\begin{lemma}\label{lem-block-adjust}
Keep the notation as above. Assume that \(\ell\) is odd, and that 
\(\eta\) and \(\varphi\) are real-valued such that they have respectively \(K\)-invariant extensions to $A$ and $\N_A(Q)$, and that every element in \(\IBr_\ell(A/S)\) with \(2\)-power order is
\(K\)-invariant. Then  such extensions of $\eta$ and $\varphi$  may be chosen to satisfy the conditions \eqref{eq-ffz-block} and \eqref{eq-ffz-twist}.
\end{lemma}
\begin{proof}
Let $A_1/S$ be the Hall $\ell'$-subgroup of $A/S$ and  $A_0/S$  the Hall $2'$-subgroup of $A_1/S$. Then $A_0/S$ is  the Hall \(\{2,\ell\}'\)-subgroup of \(A/S\). 
Since $\IBr_\ell(A_0/S)$ has odd order, similar to the proof  of Lemma \ref{lem-real}, there are unique real-valued extensions to \(A_0\) and \(\N_{A_0}(Q)\).

Let \(\widehat\eta\) and \(\widehat\varphi\) be given extensions of \(\eta\in\IBr_\ell(S)\) and \(\varphi\in\IBr_\ell(\N_S(Q))\) to \(A_1\) and \(\N_{A_1}(Q)\), respectively. The restriction \(\widehat\eta|_{A_0}\) differs from the unique real-valued extension of \(\eta\) by a unique linear character \(\lambda\in\IBr_\ell(A_0/S)\). Since the unique real-valued extension is \(K\)-invariant, the uniqueness forces \(\lambda\) to be \(K\)-invariant.

Write \(A/S=(A/S)_2\times (A/S)_{2'}\). The linear character \(\lambda\in\IBr_\ell(A_0/S)\subseteq\IBr_\ell((A/S)_{2'})\) extends uniquely to a linear character \(\widehat\lambda\in\IBr_\ell(A/S)\) which is trivial on \((A/S)_2\). Thus  \(\widehat\lambda\) is also 
\(K\)-invariant. There is a similar description for $\varphi$.
Let \(\widetilde\eta=\widehat\lambda\otimes\widehat\eta\) and \(\widetilde\varphi=\widehat\lambda\otimes\widehat\varphi\). Then \(\widetilde\eta|_{A_0}\) and \(\widetilde\varphi|_{\N_{A_0}(Q)}\) are the unique real-valued extensions, and the new extensions \(\widetilde\eta\) and  \(\widetilde\varphi\) remain \(K\)-invariant.

Similar to the proof of Lemma \ref{lem-real}, we have $\bl(\widetilde\varphi|_{\N_{A_0}(Q)})^{A_0}=\bl(\widetilde \eta|_{A_0})$.
By Lemma~\ref{lem-block-twists}, \(\bl(\widetilde\varphi)^{A_1}=\lambda\cdot\bl(\widetilde\eta)\).
Let \(\lambda=\lambda_2\lambda_0\) for $\lambda_2\in\IBr_\ell((A/S)_2)$ and $\lambda_{2'}\in\IBr_\ell((A/S)_{2'})$. 
Note that the block \(\bl(\widetilde \eta|_{A_0})\) is \(A_1\)-invariant because $\widetilde\eta|_{A_0}$ is irreducible. 
The block \(\lambda_{2'}\cdot \bl(\widetilde\eta)\) covers
\((\lambda_{2'}|_{A_0})\cdot \bl(\widetilde \eta|_{A_0})\). Since \(\lambda_2\) is trivial on \(A_0\)
and \(\bl(\widetilde\varphi)^{A_1}\) covers \(\bl(\widetilde \eta|_{A_0})\), these two blocks of \(A_0\) coincide.
Thus \(\bl(\widetilde \eta)\) and \(\lambda_{2'}\cdot \bl(\widetilde \eta)\) both cover \(\bl(\widetilde \eta|_{A_0})\).
Transitivity of linear characters for the cyclic \(\ell'\)-quotient
\(A_1/A_0\) gives  \
\[
\lambda_{2'}\cdot \bl(\widetilde\eta)=\beta_2 \cdot\bl(\widetilde\eta),
\]
where \(\beta_2\in\IBr_\ell(A_1/A_0)\). \
If \(m\) is the odd order of \(\lambda_{2'}\), then 
\(\beta_2^m \cdot \bl(\widetilde\eta)=\bl(\widetilde\eta)\). 
Since \(\beta_2\) has \(2\)-power order, 
\(\lambda_{2'} \cdot \bl(\widetilde\eta)=\beta_2 \cdot \bl(\widetilde\eta)=\bl(\widetilde\eta)\).
It follows that \(\bl(\widetilde\varphi)^{A_1}=\lambda_2\cdot \bl(\widetilde\eta)\).

Also, \(\lambda_2\) extends uniquely to a \(2\)-power-order
linear Brauer character $\widetilde\lambda_2$ of \(A/S\). Note that $\widetilde\lambda_2$ is  \(K\)-invariant by assumption.
Since the \(\IBr_\ell(A/S)\)-orbit of \(\bl(\widetilde\eta)\) contains a unique \(K\)-invariant block, and both \(\bl(\widetilde\eta)\) and \(\widetilde\lambda_2\cdot\bl(\widetilde\eta)\) lie in this orbit and are \(K\)-invariant,  we obtain \(\widetilde\lambda_2\cdot\bl(\widetilde\eta)=\bl(\widetilde\eta)\).
Thus \(\bl(\widetilde\varphi)^{A_1}=\lambda_2\cdot\bl(\widetilde\eta) =\bl(\widetilde\eta)\). Finally,  Theorem \ref{intermediate-group argument} now gives the assertion. We are done.
\end{proof}

\section{\texorpdfstring{The prime \(\ell\in\{2,3\}\)}{The prime ell=2 or 3} }\label{sec-two}
In the section, we keep $S=G_2(q)$ and $\Aut(S)$ as in Section \ref{sec 3}.  Let $\ell=2$ or $3$.  When \(p=2\) or $3$, this is the defining-characteristic case, which is handled by \cite[Theorem~1.6]{FFZ2026}. Thus we assume that \(q\geq 5\) and $2\nmid q$ for $\ell=2$, and that $q\geq 5$ and $3\nmid q$ for $\ell=3$. 
In addition, all $\ell$-blocks with cyclic defect group can be handled by Proposition~\ref{prop-cyclic}.

\subsection{\texorpdfstring{The case for $2$-blocks}{The case for 2-blocks}}
\begin{lemma}\label{lem:4.1}
Assume that  \(q\geq 5\) with $2\nmid q$. Let $B$ be a $2$-block of $S$ with non-trivial and non-cyclic defect group. Then all elements in \(\IBr_2(B)\) and all $B$-weight characters are real-valued. In particular, if $B$ is the principal block, then these characters are rational-valued.
\end{lemma}
\begin{proof}
Suppose that $B$ is the principal block. For global characters,
by \cite[Appendix~B.3.1]{SchulteThesis2015}, the corresponding ordinary basic set  is 
$\{X_{11},X_{17},X_{18},X_{13},X_{14},X_{15},X_{12}\}$.
For $X_{13},X_{14}$, they have same degree by \cite[Appendix~B.2]{SchulteThesis2015}. However, when $3\nmid q$, their the rational values(see \cite[Appendix~B.3]{SchulteThesis2015}) are 
\[
 X_{13}(u_1)=-\frac{q(q^2-1)}3,\quad
 X_{14}(u_1)=\frac{q(2q^2+1)}3.
\]
So they are rational-valued, including when \(p=3\) because in the case, there is indeed a special group automorphism \(\Gamma\) that swaps \(X_{13}\) and \(X_{14}\) by \cite[Proposition~12.1]{SchulteThesis2015}, but this does not contradict rationality. For the remaining characters are individually determined by their degrees. So they are also rational-valued. Note that the basic-set matrix is invertible, so every element in $\IBr_2(B)$ is rational-valued. 

For local characters, if $(R, \varphi)$ is a $B$-weight, then by \cite[Proposition~4.25]{Schulte2016}, $\N_S(R)/R$ has the following five possibilities: $\GL_3(2)$, $S_3$, $1$, $S_3\times S_3$ and $(C_3\times C_3)\rtimes C_2$. Here,  the non-trivial element 
of $C_2$ acting on $C_3 \times C_3$ by inversion. The corresponding $B$-weight character $\varphi$ has the following possibilities: 
the Steinberg character $\St\in\Irr(\GL_3(2))$, the unique degree-two character of $S_3$, $1$, the unique degree-four character of  $S_3\times S_3$, and four degree-two characters of $(C_3\times C_3)\rtimes C_2$. Among the first four cases are each uniquely determined by their degrees, so they are real-valued because complex conjugation preserves irreducibility and degrees. In fact, by the character tables of \(\GL_3(2)\) and \(S_3\), they are rational-valued.
For the last case, the degree-two characters are of the form
$\varphi=\Ind_{C_3\times C_3}^{(C_3\times C_3)\rtimes C_2}(\lambda)$,
where $1\ne\lambda\in\Irr(C_3\times C_3)$. So $\varphi(x)=\lambda(x)+\lambda(x^{-1})\in\{2,-1\}$ for any $x\in C_3\times C_3$ and $\varphi(x)=0$ for \(x\notin C_3\times C_3\).
Thus these characters are rational-valued.

Suppose that $B$ is a non-principal, non-trivial and non-cyclic block.  For global characters, as in \cite[Section~3]{TrefethenVinroot2020}, the only non-real-valued ordinary irreducible characters of \(S\) are the two cuspidal unipotent characters with degree $\frac{q(q^2-1)^2}{3}$, denoted by \(X_{19,1},X_{19,2}\). Since $|S|_2=((q^2-1)^2)_2=X_{19,i}(1)_2$ for $i=1,2$, these two characters have \(2\)-defect zero. Therefore, every character in $\Irr(B)$ is real-valued. Note that the decomposition matrix has full column rank for $B$, so  every element in $\IBr_2(B)$ is real-valued.

For local characters, by \cite[Proposition~4.27]{Schulte2016}, distinct $B$-weight classes have non-isomorphic radical subgroups, or there is only one weight class. If \((R,\varphi)\) and \((R,\overline\varphi)\) are \(S\)-conjugate, then the conjugating element belongs to \(\N_S(R)\), and its inner action on \(\varphi\) is trivial. Therefore, we obtain
\(\varphi=\overline\varphi\). We complete the proof.
\end{proof}

We next consider simultaneous equivalence in every positive-defect $2$-block of $S$ with non-cyclic defect group. 
\begin{lemma}\label{lem:4.2}
Assume that  \(q\geq 5\) with $2\nmid q$. 
Let $B$ be a $2$-block of $S$ with non-trivial and non-cyclic defect group. Then there exists an $(\mathcal{H}_2\times\Aut(S))_B$-equivalent bijection between $\IBr_2(B)$ and $\cW_2(B)$. 
\end{lemma}
\begin{proof}
Suppose that $B$ is the principal block. Then by the proof of Theorem \cite[Proposition 4.39]{Schulte2016}, there exists an $\Aut(S)$-equivalent bijection $\Omega_{B}:\IBr_{2}(B)\longrightarrow\cW_2(B)$,
including when \(p=3\). Together with Lemma \ref{lem:4.1}, both sets are fixed pointwise by $\mathcal{H}_2$. Thus $\Omega_B$ is $(\mathcal{H}_2\times \Aut(S))$-equivalent.

Suppose that $B$ is a non-principal, non-trivial and non-cyclic block. Then by the proof of Theorem \cite[Proposition 4.39]{Schulte2016}, there exists an trivially $\Aut(S)_B$-equivalent bijection $\Omega_{B}:\IBr_{2}(B)\longrightarrow\cW_2(B)/S$. Next, we consider
the action of $(\mathcal{H}_2\times \Aut(S))_B$ on both sets. 
In the case, by \cite[Section 4.1.4]{Schulte2016}, $B$ has the block 
type $B_3\ (3\nmid q)$; \(\{B_{1a},B_{1b},B_{2a},B_{2b}\}\);
\(\{B_{X_1},B_{X_2}\}\). The following results are in \cite[Appendix B]{SchulteThesis2015} and \cite[Proposition 4.27]{Schulte2016}.

For $B=B_3$, the basic set is $\{X_{32}, X_{33}, X_{31}\}$ with distinct degrees, and the decomposition matrix is unitriangular.  Three of the corresponding  $S$-conjugate classes of weight have non-isomorphic radical subgroups. For \(B\in\{B_{1a},B_{1b},B_{2a},B_{2b}\}\), the basic set is $\{X_{I}', X_{I}\}$ with distinct degrees, and the $2$-decomposition matrix is unitriangular. Two of the corresponding $S$-conjugate classes of weight have non-isomorphic radical subgroups.
For \(B\in\{B_{X_1},B_{X_2}\}\), it has one Brauer character and the unique corresponding $S$-conjugate class of $B$-weight. 
In either case, these actions preserve degrees and subgroup isomorphism types, so it is clear that both sets are fixed pointwise by $(\mathcal{H}_2\times \Aut(S))_B$. We are done.
\end{proof}
\begin{proposition}\label{l=2} 
The group \(G_2(q)\) with \(q\geq5\), satisfies the inductive BNAW condition at \(\ell=2\).
\end{proposition}
\begin{proof} 
For odd \(q\) and non-cyclic blocks, Lemma \ref{lem:4.2} gives the required  bijection for each such a block. The union of these blocks satisfies the required bijection of Lemma \ref{lem-real}. Lemma \ref{lem:4.1} shows that all global and weight characters are real-valued. Also, note that the group $\IBr_2(A/S)$ has odd order. Thus in the case, we apply Lemma~\ref{lem-real}. For all cyclic blocks, we apply Proposition~\ref{prop-cyclic}. For even \(q\), apply \cite[Theorem 1.6]{FFZ2026}. We complete the proof. \end{proof}

\subsection{\texorpdfstring{The case for the principal $3$-block}{The case for the principal 3-block}}

\begin{proposition}\label{prop-mod-principal-three}
Assume that \(q\geq5\) with \(3\nmid q\). Let $B_0$ be the principal $3$-block of $S$. Then  all elements in \(\IBr_3(B_0)\) and all $B_0$-weight characters are $\mathcal{H}_3$-invariant. Moreover, there exists an $(\mathcal{H}_3\times \Aut(S))_{B_0}$-equivalent bijection 
\[
 \Omega_{B_0}:\IBr_3(B_0)\longrightarrow\cW_{3}(B_0)
\]
such that the corresponding characters satisfy the conditions \eqref{eq-ffz-block} and \eqref{eq-ffz-twist}.
\end{proposition}
\begin{proof}
For global characters, if \(q\equiv1\pmod3\), then by  \cite[Table~B.3 and Remark~B.3]{SchulteThesis2015}, the corresponding ordinary basic set is
 $\{X_{11},X_{18},X_{19,1},X_{14},X_{15},X_{16},X_{12}\}$,
and for \(q\equiv-1\pmod3\), we replace \(X_{15}\) by \(X_{17}\).
In both cases, the character $X_{19,1}$ may be replaced by $X_{19,2}$ without changing the decomposition matrix. In particular, we have
$\varphi_{19}=X_{19,1}^\circ=X_{19,2}^\circ$. 
Similar to the case of $\ell=2$, for \(X_{13},X_{14}\), they also have the same degree by \cite[Appendix B.2]{SchulteThesis2015}, but they have non-equal rational values
\[
X_{13}(u_1)=-\frac{q(q^2-1)}3,\quad
X_{14}(u_1)=\frac{q(2q^2+1)}3.
\]
Therefore, any Galois automorphism fixes $X_{13}$ and $X_{14}$.
The remaining characters are individually determined by
their degrees. So they are also $\mathcal{H}_3$-fixed.
Note that the basic-set matrix is invertible, so these corresponding Brauer characters are also $\mathcal{H}_3$-fixed. In fact, these seven characters are rational-valued. Together with \cite[Proposition~4.11]{Schulte2016}, all elements in 
$\IBr_3(B)$ are $(\mathcal{H}_3\times \Aut(S))_{B_0}$-invariant.

Let $(R,\varphi)$ be a $B_0$-weight, and let \(a=v_3(q^2-1)\). If $a=1$, then by \cite[Propositions 4.32 and 4.33]{Schulte2016}, \(R\) is extraspecial of order \(27\), which is Sylow $3$-subgroup of $S$, and $ E=\N_S(R)/R$ has order \(16\). Moreover, \(\C_S(R)=\Z(R)\).
So \(E\) embeds in \(\Out(R)\cong\GL_2(3)\) and it is a Sylow
$2$-subgroup. Thus
\[
 E\cong SD_{16}=\langle x,y\mid x^8=y^2=1,\ xyx^{-1}=x^3\rangle.
\]
Note that $x^i$ is $y$-conjugate to its cube. If $i$ is even, $x^i y$ is an involution. If $i$ is odd, $(x^i y)^3 = x^{i+4} y$, which is conjugate by $x^2$. Thus $\mathcal{H}_3$ fixes all elements in $\Irr(E)$.

%Its every element is uniquely written as \(x^i\) or \(x^iy\) for \(i\in{\mathbb Z}/8{\mathbb Z}\). For any $\sigma=\sigma_3^r\in\mathcal{H}_3$ and $\theta\in \Irr(SD_{16})$, we have $\theta(g)^\sigma=\theta(g^{3^r})$ for $g\in\{x^i,x^iy\}$. However, note that $3^r\equiv1\ \text{or}\ 3\pmod8$, and one verifies directly that that every element of $SD_{16}$ is conjugate to its cube. So $\theta(g)^\sigma=\theta(g)$ for all $g$. Therefore,  every element in $\Irr(E)$ is $\mathcal{H}_3$-invariant.

If \(a>1\), then by \cite[Proposition 4.33]{Schulte2016},  \(R\) has three types. That is, the Sylow $3$-subgroup of $S$ and two types extraspecial of order \(27\). %$E=\N_S(R)/R$ is respectively isomorphic to $C_2\times C_2$, $\SL_2(3)$, or $\SL_2(3)\rtimes C_2$. 
The weight characters $\varphi$ are inflation from four linear characters of $C_2\times C_2$, the Steinberg character $\St$ of $\SL_2(3)$ with degree $3$, or the two degree-$3$ extensions $\rho_\pm$ of $\St$. For the first two cases, $\varphi$ is rational-valued. For the last case, as in the proof of \cite[Proposition~4.34]{Schulte2016}, we have $\rho_-(v_2)=-\rho_+(v_2)$, where $v_2$ is an
involution. Note that $\rho_+(v_2)\in\{-3,-1,1,3\}$. 
Any Galois automorphism preserves the common rational restriction
$\rho_\pm|_{\SL_2(3)}=\St$, so it can only fix or swap 
\(\rho_+\) and \(\rho_-\). However, swapping would change their non-zero integer values at \(v_2\), which is impossible. Thus 
two $\rho_\pm$ are $\mathcal{H}_3$-invariant. By \cite[Proposition~4.34]{Schulte2016}, when $a\geq 1$, 
all seven weight characters are \((\mathcal H_3\times \Aut(S))_{B_0}\)-invariant. Therefore, we have an \((\mathcal H_3\times \Aut(S))_{B_0}\)-equivalent bijection
\[
\Omega_{B_0}: \IBr_3(B_0)\longrightarrow \cW_3(B_0).
\]

Write \(f=3^bm\) with \(3\nmid m\), and let \(q_0=p^{3^b}\) and 
$H=G_2(q_0)$. Then by calculation, we obtain
\[
v_3(q^2-1)=v_3\bigl((q_0^2)^m-1\bigr)=v_3(q_0^2-1)+v_3(m)=v_3(q_0^2-1).
\]
Since $|S|_3=3^{\,2v_3(q^2-1)+1}$, we have $|S|_3=|H|_3$, and thus a Sylow $3$-subgroup \(P\) of \(H\) is also a Sylow $3$-subgroup of \(S\).  The field automorphisms of order dividing \(m\) fix \(H\) pointwise and centralize \(P\). Let  $A=\Aut(S)=S\rtimes\langle F_p\rangle$ and \(A_1/S\)  the Hall \(3'\)-subgroup of \(A/S\). Then $A_1=S\rtimes\langle F_p^{\,3^b}\rangle$, and thus $A_1=S\C_{A_1}(P)$.  Note that all elements in $\IBr_3(B_0)$ are $A$-fixed, so they are $A_1$-invariant.

Let $B_0'$ be the principal $3$-block of $A_1$. By \cite[Theorem~2.3]{NavarroRizoSchaefferFry2023}, the restriction  map gives a bijection between $\Irr(B_0')$ and $\Irr(B_0)$. Restriction carries projective characters to projective characters and is injective on the ordinary block-character space.  Therefore, we obtain $l(B_0')\leq l(B_0)$. Note that \(A_1/S\) is a cyclic $3'$-group and  every
\(A_1\)-invariant Brauer character of $\IBr_3(B_0)$ extends to $A_1$. By Lemma~\ref{lem-block-twists}, there is a suitable linear character of $A_1/S$ such that it's an extension in \(B_0'\).  So we have also $l(B_0')\geq l(B_0)$.  Thus every \(\eta\in\IBr_3(B_0)\) has exactly one extension \(\eta_1\in\IBr_3(B_0')\). Moreover, the action of \(\Irr(A_1/S)\) on \(B_0\) is free by the uniqueness of extension.

The equality \(A=S\N_A(Q)\) gives \(A_1=S \N_{A_1}(Q)\), and thus
$\N_{A_1}(Q)/\N_S(Q)\cong A_1/S$. \(\varphi\) is \(\N_{A_1}(Q)\)-invariant, so it has an extension \(\varphi'_1\) to \(\N_{A_1}(Q)\).
A defect group \(R\) of \(\bl(\varphi'_1)\) contains the normal  $3$-subgroup \(Q\), and so $\C_{A_1}(R)\leq \C_{A_1}(Q)\leq \N_{A_1}(Q)$.
The block induction \(\bl(\varphi'_1)^{A_1}\) is consequently defined, and it covers \(B_0\) because $\bl(\varphi)^S=B_0$. Together with
Lemma~\ref{lem-block-twists}, twisting \(\varphi'_1\) by a linear character of $\Irr(\N_{A_1}(Q)/\N_S(Q))$ gives an extension \(\varphi_1\)
such that $\bl(\varphi_1)^{A_1}=B_0'$. If another local extension $\varphi_1'$ satisfies $\bl(\varphi_1')^{A_1}=B_0'$, it
differs from \(\varphi_1\) by a linear character inflated from
\(A_1/S\). However, the free action on $B_0$ forces $\varphi_1=\varphi_1'$. Thus, such extension of $\varphi$ is unique. 
Finally, by Theorem~\ref{intermediate-group argument}, we complete the proof.
\end{proof}

\subsection{Non-principal and non-cyclic 3-blocks for \texorpdfstring{\(q\equiv\pm1\pmod3\)}{q congruent to +-1 modulo 3}}

Let \(T=T_\pm\cong C_{q-\varepsilon}\times C_{q-\varepsilon}\) be as in \cite[Table 1]{Schulte2016}. For $\varepsilon=1$, $T=T_{+}$, and let \(U\) be the unipotent radical of the split Borel subgroup \(TU\). For $\varepsilon=-1$, $T=T_-$ can be found in \cite[Remark 4.9]{Schulte2016}. Write \(D=\OO_{3}(T)\). Note that $N:=\N_S(D)=\N_S(T)$ and $\C_S(D)=T$ with $N/T\cong D_{12}$
by \cite[Proposition 4.28]{Schulte2016}.

We first consider the case where $\varepsilon=-1$.
\begin{proposition}\label{prop-mod-three-nonprincipal-minus}
Assume that \(q\geq5\) with \(q\equiv-1\pmod3\). 
Let $B$ be a non-principal $3$-block of $S$ with non-cyclic defect group. Then  all elements in \(\IBr_3(B)\) and all $B$-weight characters are real-valued.  Moreover, there exists an $(\mathcal{H}_3\times \Aut(S))_B$-equivalent bijection 
\[
 \Omega_B:\IBr_3(B)\longrightarrow\cW_{3}(B)
\]
such that the corresponding characters satisfy the conditions \eqref{eq-ffz-block} and \eqref{eq-ffz-twist}.
\end{proposition}
\begin{proof}
Since $q=p^f\geq 5$ and \(q\equiv-1\pmod3\), this forces \(p\equiv-1\pmod3\) and  \(f\) to be odd. Thus $\Out(S)\cong C_f$ has odd order.
For any $\eta\in\IBr_3(B)$ and let $A=\Aut(S)_\eta$. Then $A/S$ has odd order. Since $B$ is a non-principal $3$-block of $S$ with non-cyclic defect group, by \cite[Section 4.1.4]{Schulte2016}, 
$B$ has the types $B_2$($q$ is odd), \(\{B_{2a},B_{2b}\}\), $B_{X_2}$.

We first prove that the relevant ordinary basic-set characters for the block $B$ are real-valued. The following results are in \cite[Appendix B]{SchulteThesis2015} and \cite[Section 4]{Schulte2016}.
For \(B_{X_2}\), the basic set is a singleton, and then it is obvious that it is real-valued. For \(B_2\), the basic set is $\{X_{22},X_{23},X_{24},X_{21}\}$. Here, \(X_{21},X_{22}\) has distinct degree, so they are fixed by all Galois automorphisms. Also, \(X_{23},X_{24}\) have the same degree. However, 
\(X_{23}(u_1)=q(q^2+1)\) and \(X_{24}(u_1)=q\)(see \cite[Appendix, Table B.4]{SchulteThesis2015}), so these two values are distinct rational numbers. Thus any Galois automorphism cannot swap these two characters, and then all $X_{22},X_{23},X_{24},X_{21}$ are rational-valued.  For \(B_{2a}\) or \(B_{2b}\), by \cite[Proposition 4.37]{Schulte2016}, the corresponding  basic set is parameterized by a certain $3'$-order linear character $\theta$ of $T$. The longest element $w_0$ of the Weyl group $W(G_2)\cong N/T$ acts by inversion on $T$, so there is  $v\in N$ such that $\theta^v=\theta^{-1}$. Moreover, in the dual group $S^*$, the associated  semisimple element $s$ is $S^*$-conjugate to $s^{-1}$. Thus complex conjugation sends the Lusztig series $\mathcal{E}(S,s)$ to itself. Since $N_\theta/T\cong C_2$ by \cite[Proposition 4.37]{Schulte2016}, $\mathcal{E}(S,s)$ contains two ordinary characters, which forms a basic set. By the Jordan decomposition, these two characters have distinct degrees. As in \cite[Appendix B]{SchulteThesis2015}, the corresponding  characters $X_I$ and $X_{I}'$ are real-valued. 

We now prove that every element in $\IBr_3(B)$  is $(\mathcal{H}_3\times \Aut(S))_B$-invariant. For $B_{X_2}$,  the unique Brauer character is obviously fixed.
For \(B_2\), by the invertible basic-set matrix(see \cite[Appendix B.3.1]{SchulteThesis2015}), the four elements in \(\IBr_3(B_2)\) are also rational-valued. So they are $\mathcal{H}_3$-fixed, and together with \cite[Proposition 4.11]{Schulte2016},  $(\mathcal{H}_3\times \Aut(S))_B$ fixes these four characters individually. For \(B_{2a}\) and \(B_{2b}\), the two Brauer characters have distinct degrees, and so they 
are also fixed by $(\mathcal{H}_3\times \Aut(S))_B$.

For local characters, let $a\in\mathcal{H}_3\times \langle F_p\rangle$ stabilize $B$ and $(R, \varphi)$ be a $B$-weight. For \(B_{2a}\) or \(B_{2b}\), $N_\theta=\langle n,T\rangle$ and  $N_\theta/T\cong C_2$. Here, $\theta=\theta_0^i\times\theta_0^i$ or $\theta_0^i\times\theta_0^{-i}$ for  $0<i<q+1$ and $n^2=h(-1,-1,1)$ satisfy $\theta(n^2)=1$ by the proof of \cite[Proposition 4.37]{Schulte2016}.
The corresponding  weight character is
\[
\varphi_\pm=\Ind_{N_\theta}^N(\psi_\pm),
\]
where \(\psi_\pm\in\Irr(N_\theta\mid\theta)\) denotes two extensions of $\theta$ and $\psi_\pm(n)=\pm1$. 
The representative element \(v\) satisfies $\theta^v=\theta^{-1}$ and $[v,n]=1$. So $\overline{\psi_\pm}|_T=\theta^{-1}=\psi_\pm^v|_T$ and $\overline{\psi_\pm}(n)=\psi_\pm^v(n)$. Then 
$\overline{\psi_\pm}=\psi_\pm^v$, and thus
\[
\overline{\varphi_\pm}=\Ind_{N_\theta}^N(\overline{\psi_\pm})
=\Ind_{N_\theta}^N(\psi_\pm^v)=\varphi_\pm.
\]
 \(\theta^a=\theta^{\,3^r p^j}\). We check that its six Weyl conjugates give $\theta^a\in\{\theta,\theta^{-1}\}$. If $\theta^a=\theta$, then 
$\psi_\pm^a=\psi_\pm$. If $\theta^a= \theta^{-1}\neq \theta$, since 
$[n,v]=1$, we have  $\psi_\pm^a=\overline{\psi_\pm}$. Therefore, $\varphi_\pm^a=\varphi_\pm$.
In the \(B_2\) case, by \cite[Proposition 4.35]{Schulte2016},  the order of $\theta$ is $2$, $N_\theta=\langle T, n_b(1), v\rangle$ and $N_\theta/T\cong C_2\times C_2$, the four extensions of $\theta$ to $N_\theta$ take values in $\{1,-1\}$ on $T$, $n_b(1)$ and $v$, so 
these four extensions and their induced characters in $N$ are rational-valued. Thus these four weight characters are $a$-fixed.
For $B_{X_2}$, there is only one weight class by \cite[Proposition 4.38]{Schulte2016}, so it is  $a$-fixed.  The weight character can be written as $\varphi=\Ind_T^N(\theta)$, and since \(\theta^{-1}=\theta^v\),  we have  $\overline\varphi=\Ind_T^N(\theta^{-1})=\varphi$.
In either case, every local character is real-valued and  $(\mathcal{H}_3\times \Aut(S))_B$-invariant.

For these blocks $B_2, B_{2a}, B_{2b}, B_{X_2}$, choose a representative \(B\) from each orbit of these blocks under the action of \(\mathcal H_3\times\Aut(S)\), and then choose an arbitrary bijection $\Omega_{B_*}:\IBr_3(B_*)\rightarrow\cW_3(B_*)$.
For \(B=B_*^a\), we define
\[
\Omega_B(\eta^\gamma)
=\Omega_{B_*}(\eta)^\gamma.
\]
The preceding pointwise stabilizer statements make $\Omega_B$ is well-defined, block-preserving, and $(\mathcal{H}_3\times \Aut(S))_B$-equivalent. Also, since $\IBr_3(A/S)$ has odd order, Lemma~\ref{lem-real} shows that conditions \eqref{eq-ffz-block} and \eqref{eq-ffz-twist}. We are done.
\end{proof}

We next consider the case where $\varepsilon=1$. In the following, as in Subsection \ref{sec 2.1}, $k$ is an algebraically closed field of characteristic $\ell$, and $\mathcal{O}$ is the valuation ring in a sufficiently large splitting $\ell$-modular system. %In particular, we take $\ell=3$.

\begin{lemma}\label{lem-mod-selfdual}
Let $X$ be a finite group and \(M\) a finite dimensional self-dual \(kX\)-module.  If its composition factors are pairwise non-isomorphic self-dual simple modules, then \(M\) is semisimple.
\end{lemma}
\begin{proof}
Let \(L\) be a simple quotient of \(M\), so there is an epimorphism 
\(f\colon M\rightarrow L\). Note that \(M\cong M^*\) and \(L\cong L^*\), so the duality yields a monomorphism 
\(\iota\colon L\hookrightarrow \operatorname{soc}(M)\),
where the latter denotes the socle of \(M\). Consider the composite \(f\circ \iota\colon L\to L\). If \(f\circ\iota = 0\), then the image $\operatorname{im}(\iota)$ is  contained in the kernel $\ker(f)$. Thus \(L\) is a composition factor of $\ker(f)$  and  $M/\ker(f)$. This shows that \(L\) occurs twice among the composition factors of \(M\), a contradiction. So we obtain \(f\circ\iota\neq 0\). 

Since \(L\) is simple,  \(f\circ\iota\) to be an automorphism of \(L\).
It follows that \(\iota\) is a split injection and 
\(M = \operatorname{im}(\iota) \oplus \ker(f) \cong L\oplus \ker(f)\).
Note that the summand \(M':=\ker(f)\) satisfies \(M'\cong (M')^*\) with distinct self-dual simple composition factors.
Induction on the length of a composition sequence of $M$, we obtain that \(M'\) is semisimple, and so \(M\) is also semisimple.
\end{proof}

\begin{lemma}\label{lem-mod-three-principal-series}
Keep $S$, $T$ and $U$ as above. Assume that \(q\geq5\) with \(q\equiv1\pmod3\). Let \(B\) be a non-principal $3$-block of $S$ with non-cyclic defect group $D$. Choose a maximal $B$-Brauer pair $(D,b)$, let $\theta\in\IBr_3(b)$, and  write 
\[
 M_\theta=\Ind_{TU}^{S}\Infl_{T}^{TU}(k_\theta),
\]
where $k_\theta$ denotes one dimensional $kT$-module affording  $\theta$. Then \(M_\theta\) is a direct sum of all simple \(kB\)-modules and  each summand has multiplicity one. Moreover, each such simple module has trivial source and vertex \(D\).
\end{lemma}

\begin{proof}
Since $B$ is a non-principal $3$-block of $S$ with  non-cyclic defect group, by \cite[Section 4.1.4]{Schulte2016}, it has the three block 
type $B_2\ (2\nmid q)$, \(\{B_{a},B_{b}\}\), \(B_{X_1}\). 
We next view the unique character $\theta$ of $b$ as an ordinary character with $3'$-order. By \cite[Appendix~B.3.2]{SchulteThesis2015}, the irreducible ordinary constituents of $\chi_\theta:=\Ind_{TU}^{S}\Infl_T^{TU}(\theta)$
in the decomposition matrix are respectively  
$\{X_{21},X_{22},X_{23},X_{24}\}$, \(\{X'_I,X_I\}\), \(X_I\).
Then the corresponding irreducible  Brauer characters(or simple $kB$-modules) are denoted respectively by  
$\{\varphi_{21},\varphi_{22},\varphi_{23},\varphi_{24}\}$, \(\{\varphi'_I,\varphi_I\}\), \(\varphi_I\). Moreover, each such character appears only once. Therefore, the composition factors of  \(M_\theta\) are exactly the above simple modules, and each appears once.

We now show that  \(M_\theta\) is self-dual and its all composition factors are also self-dual. Induction and Inflation are compatible with contravariant duality, so $M_\theta^*\cong\Ind_{TU}^{S}\Infl_T^{TU}(k_{\theta^{-1}})$.
In the Weyl group of type \(G_2\), the longest element \(w_0\) acts by inversion on the torus. Take its representative \(n_0\), and let $TU^-$ denote the opposite Borel subgroup. Conjugation sends \(TU\) to \(TU^-\) and \(\theta^{-1}\) to \(\theta\), so obtain
\[
M_\theta^*\cong\Ind_{TU^-}^{S}\Infl_{T}^{TU^-}(k_\theta).
\]
Since the defining characteristic \(p\neq 3\) and  ${\rm char}(k)=3$, the Harish-Chandra induction, as a module functor, does not depend on the choice of parabolic subgroup sharing the same Levi complement. Thus
$\Ind_{TU^-}^{S}\Infl_T^{TU^-}(k_{\theta})\cong
\Ind_{TU}^{S}\Infl_{T}^{TU}(k_\theta)$. 
It follows that $M_\theta^*\cong M_\theta$.

By \cite[Appendix B, Table B.2]{SchulteThesis2015},
the above simple modules in all block types have distinct dimension expect for two $\varphi_{23}, \varphi_{24}$ of $B_2$, so they are self-dual. For $\varphi_{23}, \varphi_{24}$, since $X_{23}(u_1)=q(q^2+1)$ and $X_{24}(u_1)=q$, where $u_1$ is a unipotent element. Since $p\neq 3$,  we have $\varphi_{23}(u_1)=q(q^2+1)$ 
and $\varphi_{24}(u_1)=q$. Both values are real and distinct.
If $\varphi_{23}^*=\varphi_{24}$, then $q(q^2+1)=q$,
which is a contradiction. Thus these two are also self-dual. Together with Lemma~\ref{lem-mod-selfdual}, we  obtain the first result.

Finally, we shows that each simple $kB$-module has trivial source and vertex $D$. After extending $\theta$ to $TU$, we let $K_\theta=U\ker(\theta)$. Since $\theta$ has $3'$-order, $TU/K_\theta$ is a cyclic $3'$-group. Thus the group algebra  $k[TU/K_\theta]$ is semisimple, and the one dimensional module $k_\theta$ is its direct summand. By induction, $M_\theta$ is a direct summand of $\Ind^S_{TU} (k[TU/K_\theta])\cong k[S/K_\theta]$. Since $k[S/K_\theta]$ is a $3$-permutation module, $M_\theta$ is also a $3$-permutation module, and then all of its simple direct summands have trivial-source. 

Since \(q\equiv1\pmod3\), let \(a=v_3(q-1)\). Note that $D=\OO_3(T)$ and $T\cong C_{q-1}\times C_{q-1}$, so $|D|_3=3^{2a}$.
Also, $v_3(q)=v_3(q+1)=v_3(\Phi_6(q))=0$ and $v_3(\Phi_3(q))=1$.
So we obtain $|S|_3=3^{2a+1}$. By \cite[Appendix B, Table B.2]{SchulteThesis2015}, we know that the above simple module dimensions, each dimension is $\Phi_3(q)\Phi_6(q)$ multiplied by \(q^2\), \(1\), \(q\), \(q+1\), \(q(q+1)\), or \((q+1)^2\). This shows that for every simple direct summand $V$, we have $v_3({\rm dim}_k(V))=1$.
If $V$ has vertex $Q$, then by Green's divisibility theorem,  $|S:Q|_3$ divides ${\rm dim}_k(V)$. Also, $|S:Q|_3=|S|_3/|Q|$, and together with $v_3({\rm dim}_k(V))=1$, 
we obtain $|D|\leq |Q|$. On the other hand, a vertex of $V$ is contained in \(D\) because the module is induced from \(TU\). So $Q=D$.
We complete the proof.
\end{proof}

\begin{lemma}\label{lem-mod-three-local}
Keep the notations and assumptions as in Lemma~\ref{lem-mod-three-principal-series}. Let \(N=\N_S(D)=\N_S(T)\). Then there is
an isomorphism of $k[N/D]$-modules
\begin{equation}\label{eq-mod-three-brauer}
 M_\theta(D)\cong\Ind_{T}^{N}(k_\theta).
\end{equation}
Moreover, the right side is a multiplicity-free direct sum of the following simple projective \(k[N/D]\)-modules: four with dimension-\(3\)  for the block \(B_2\), two with dimension-\(6\) for the block \(B_a\) or \(B_b\), and one with dimension-\(12\) for the block \(B_{X_1}\).
\end{lemma}

\begin{proof}
Note that $D$ is a Sylow $3$-subgroup of $H:=TU$. We first prove that the \(D\)-fixed coset of $S/H$ is isomorphic to $N/T$.
Consider the left multiplication action on \(S/H\). A coset \(gH\) is \(D\)-fixed  if and only if \(g^{-1}Dg\leq H\), so there exists \(h\in H\) such that \(h^{-1}g^{-1}Dgh=D \). Thus \(gh\in \N_S(D)=N\) and 
\(gH=ghH\). That is, every \(D\)-fixed coset has a representative lying in \(N\). Conversely, if \(n\in N\), then $n^{-1}Dn=D\leq H$, so \(nH\) is indeed \(D\)-fixed. Therefore there is an isomorphism of \(N\)-sets
\[
(S/H)^D\cong N/(N\cap H).
\]
Clearly, \(T\leq \N_H(D)\). On the other hand, suppose that \(tu\in \N_H(D)\) for \(t\in T\) and \(u\in U\). Then \(u\)  normalizes \(D\). Since \(U\unlhd H\), $[D,u]\leq D\cap U=1$. Thus \(u\in \C_U(D)\). Since $\C_S(D)=T$ by \cite[Proposition 4.28]{Schulte2016}, we obtain
$\C_U(D)=U\cap T=1$, which implies \(u=1\). Thus $\N_H(D)=T$.
It follows that $(S/H)^D\cong N/T$ as \(N\)-sets.

We next prove that the isomorphism \eqref{eq-mod-three-brauer}.
From the first paragraph, for these fixed cosets of $S/H$, we  take representatives $n\in N$. This yields a map
\[
\Phi: kN\otimes_{kT}k_\theta \longrightarrow M_\theta(D),\ n\otimes 1 \longmapsto [\,n\otimes 1\,].
\]
It is well-defined because both sides satisfy $nt\otimes 1 = n\otimes \theta(t)$ for any $t\in T$. Moreover, it is also $N$-linear and sends the basis parametrized by $N/T$ to the fixed basis of the Brauer quotient. Thus it is an isomorphism of $kN$-modules.
Also, \(D\) acts trivially on both sides because
$d(n\otimes1)=n\otimes\theta(n^{-1}dn)=n\otimes1$.
Here, the last equality because  the order of \(\theta\) is coprime to \(3\). Therefore, it is an isomorphism of $k[N/D]$-modules.

We view $\theta$ as an ordinary character, and let $E=N_\theta/T$. By \cite[Propositions 4.28, 4.35-4.38, Remark 4.36]{Schulte2016},  
\(\theta\) extends to \(N_\theta\), and $E\cong C_2\times C_2$, $C_2$, or $1$ corresponds respectively to the blocks $B_2$, $\{B_a,B_b\}$, or $B_{X_1}$. In either cases, we choose an extension $\hat\theta$ of $\theta$ to \(N_\theta\). Then \(k_{\hat\theta}\) may be regarded as a one dimensional \(k[N_\theta/D]\)-module. Thus we obtain 
\[
\Ind_T^{N_\theta}(k_\theta)\cong k_{\hat\theta}\otimes_k k[E],
\]
where \(k[E]\) is  inflated to \(N_\theta\). Now \(E\) is an abelian \(3'\)-group, so $k[E]\cong\oplus_{\lambda\in\Irr(E)}k_\lambda$,
and every irreducible character \(\lambda\) is linear and occurs once. We identify every $\lambda$ with its Brauer character, then it follows that $\Ind_T^{N_\theta}(k_\theta)\cong\oplus_{\lambda\in\Irr(E)}
k_{\hat\theta\lambda}$. Thus 
\[
M_\theta(D)\cong \Ind_T^N(k_\theta)\cong\bigoplus_{\lambda\in\Irr(E)}
\Ind_{N_\theta}^N(k_{\hat\theta\lambda}).
\]

By Clifford theory, consider the restriction of each summand to $T$, 
it is clear that each summand is simple and appears once by the distinct $\lambda$. Also, note that $3\nmid|N_\theta/D|$, so \(k[N_\theta/D]\) is  semisimple, so each $k_{\hat\theta\lambda}$ is also a projective \(k[N_\theta/D]\)-module. Induction preserves projectivity, thus each summand is projective. By the induction formula, their dimensions are $|N:N_\theta|$,
which divides the order $12$ (see \cite[Table 1]{Schulte2016}) of the Wely group $W(G_2)=N/T$. Also, the number of summands is $|\Irr(E)|=|N_\theta:T|$, namely $4$, $2$, or $1$, so  $|N:N_\theta|$ is $3$, $6$, or $12$, respectively. We are done.
\end{proof}

\begin{proposition}\label{prop-mod-three-nonprincipal}
Assume that \(q\geq5\) with \(q\equiv1\pmod3\). Let $B$ be
a non-principal $3$-block of $S$ with non-cyclic defect group $D$, and let $V$ be a direct summand of $M_\theta$ coming from Lemma \ref{lem-mod-three-principal-series}. Then there exists an $(\mathcal{H}_3\times \Aut(S))_B$-equivalent bijection 
\[
 \Omega_B:\IBr_3(B)\longrightarrow\cW_{3}(B),\
 V\longmapsto [D,V(D)]
\]
such that the corresponding characters satisfy the conditions \eqref{eq-ffz-block} and \eqref{eq-ffz-twist}.
\end{proposition}

\begin{proof}
By Lemma~\ref{lem-mod-three-principal-series}, the modules \(V\)  are precisely the $kB$-simple modules, and have trivial source and vertex \(D\). Their Brauer quotients $V(D)$ are non-zero indecomposable projective $k[N/D]$-modules by \cite[Theorem~2.2]{Wildon2009}.  By
Lemma~\ref{lem-mod-three-local}, each is a summand of $M_\theta(D)$, thus is simple.  Additivity of Brauer quotients and
the multiplicities in  Lemmas \ref{lem-mod-three-principal-series} and \ref{lem-mod-three-local}  give a  required bijection.

The classification in \cite[Propositions~4.28 and~4.35--4.38]{Schulte2016} shows that these are all weights of the corresponding blocks $B$ and that the radical subgroup is \(D\). Note that the construction by Brauer quotients commutes with both Galois automorphisms and group automorphisms. So the got bijection is 
$(\mathcal{H}_3\times \Aut(S))_B$-equivalent. Finally, 
Proposition~\ref{lem-brauer} supplies conditions \eqref{eq-ffz-block} and \eqref{eq-ffz-twist}.
\end{proof}

\section{\texorpdfstring{The primes dividing $q-1$}{The primes  dividing q-1}}\label{sec-modules}
As in Subsection \ref{sec 2.1}, \(k\) is an algebraically closed field of characteristic \(\ell\), and \(\mathcal O\) is the
valuation ring in a sufficiently large splitting \(\ell\)-modular system.

We keep $S=G_2(q)$ as in Section \ref{sec 3}. Assume that $\ell\geq 5$ dividing $q-1$. 
%By \cite{Schulte2016}, we know that the $\ell$-blocks of $S$ have either cyclic or maximal defect. All cyclic blocks can be handled by Proposition~\ref{prop-cyclic}. 
Let \(T\) be a split maximal torus of $S$ and \(U\) the unipotent radical of a Borel subgroup \(TU\). Write \(P=\OO_{\ell}(T)\).
\begin{lemma}\label{lem-mod-split-corner}
Keep the notations as above. Let \(\ell\geq5\) divide \(q-1\) and \(B\) an $\ell$-block of \(\mathcal{O}[S]\) with defect group \(P\).
Choose a maximal $B$-Brauer pair \((P,\bar{c})\), let $\theta\in\IBr_\ell(\bar{c})$ and write \(c\) for the unique  lift of $\bar{c}$ over $\mathcal{O}$. Then there exists an isomorphism of interior $P$-algebras 
\[
\mathcal{O}[P]\cong \mathcal{O}[T]c.
\]
Let $b$ be the Brauer correspondent of $B$ in \(\mathcal{O}[\N_S(P)]\) and write
$E=\N_S(P)_\theta/\C_S(P)$. Then the source algebras of \(B\) and \(b\) are isomorphic as interior \(P\)-algebras, which are isomorphic to the twisted group algebra $\mathcal{O}_*[P\rtimes E]$. 
\end{lemma}
\begin{proof}
Since $\ell\geq 5$ divides $q-1$, we have $|S|_\ell=((q-1)^2)_\ell=|P|$. Then $P$ is a Sylow $\ell$-subgroup of $S$. The standard centralizer and normalizer properties of the split torus $T$ give $\C_S(P)=T$ and $N:=\N_S(P)=\N_S(T)$. So the inertial quotient of $B$ associating with $(P,\bar{c})$ is the $\ell'$-group $\N_S(P,\bar{c})/P\C_S(P)=N_\theta/\C_S(P)=E$. %In fact, its order divides $12$ Since  $E$  is a subgroup of the Weyl group $W(G_2)\cong N/T$.

We next apply  \cite[Sections 3.1-3.3]{Puig1990} by taking $(G,H,I,b')=(S,T,U,c)$. Let $T_0=\OO_{\ell'}(T)$. Then $T=P\times T_0$, and $c=\frac{1}{|T_0|}\sum_{t\in T_0}\theta(t^{-1})t$. Thus $tc=\theta(t)c$ for every $t\in T_0$, and the map $u\mapsto uc$ gives an isomorphism of interior $P$-algebras  $\mathcal O[P]\cong\mathcal O[T]c$.
In particular, $\mathcal O[T]c$ is local, so $c$ is a primitive idempotent of $\mathcal O[T]c$.

Let $e_U=\frac{1}{|U|}\sum_{u\in U}u$. Since $T$ normalizes $U$, $te_U=e_Ut$ for every $t\in T$, and then
$c$ and $e_U$ commute.  Thus $ce_U$ is a $P$-fixed idempotent of $\mathcal O[S]$. Note that $S=\bigcup_{w\in W(G_2)}UTn_wTU$, where \(n_w\in N\) is a representative of the Weyl group element \(w\in W(G_2)\). So $S=UNU$. For any $x=unv$, where $u,v\in U$ and $n\in N$, we obtain
\[ce_Uxce_U=ce_U(unv)ce_U=e_Ucnce_U
 =e_Unc^nce_U,
\]
where $c^n=n^{-1}cn$. If $n\notin N_\theta$, then $c^n$ and $c$ are distinct block idempotents of $\mathcal O[T]$, and hence $c^nc=0$.
If $n\in N_\theta$, then $ce_Uxce_U=e_Unce_U$. Thus it follows that
\[
ce_U\mathcal O[S]ce_U=e_U\mathcal O[N_\theta]ce_U.
\]

Finally, by \cite[Theorem~3.4 and Corollary~3.6]{Puig1990}, the source algebra of \(B\) is isomorphic to the twisted group algebra $\mathcal O_*[P\rtimes E]$ as interior \(P\)-algebras. 
Here, the corresponding Dade $P$-algebra is $\mathcal O$.
Similarly, for the Brauer correspondent $b$ of $B$, Puig's construction in \cite{Puig1990} gives the same interior \(P\)-source algebra.
\end{proof}

\begin{corollary}\label{lem-mod-split-sources}
Keep the notations and assumptions as in Lemma~\ref{lem-mod-split-corner}. Let $V$ be a simple \(kB\)-module.
Then $V$ has trivial source and vertex \(P\),  $V(P)$ is a simple
module whose inflation to \(N\) belongs to \(b\), and the map $V\mapsto V(P)$ gives a bijection  
\[
\IBr_\ell(B)\longrightarrow\IBr_\ell(b).
\]
Moreover, the latter set parametrizes the $B$-weights with radical subgroup $P$.
%Let \(\varphi\in\Irr(N/P)\) correspond to \(V(P)\). Then the pair \((P,\varphi)\) is a \(B\)-weight.
\end{corollary}
\begin{proof}

By Lemma \ref{lem-mod-split-corner}, after reduction modulo $\ell$, 
the source algebra of \(B\) is isomorphic to $k_*[P\rtimes E]$
as interior \(P\)-algebras. Let \(i\in(kB)^P\) be a source idempotent element, and  identify $A=ikBi\cong k_*[P\rtimes E]$
as \(P\)-interior algebras.

Let \(V\) be a simple \(kB\)-module and write \(W=iV\).
Then the Morita equivalence shows that $ W\neq0$, $W$ is a $kA$-module and  $V\cong kSi\otimes_A W$. Note that \(J(kP)A\) is nilpotent and that $A/J(kP)A\cong k_*E$ is semisimple because \(\ell\nmid |E|\). 
Thus \(J(A)=J(kP)A\) and \(P\) acts trivially on \(W\).
Since \(W\) is a \(A/J(kP)A\)-simple module, it is a direct summand of $A/J(kP)A$. Using $A/J(kP)A\cong A\otimes_{kP}k$, we obtain
that $V$ is a direct summand  of
\[kSi\otimes_A(A\otimes_{kP}k)\cong kSi\otimes_{kP}k.\]
Right multiplication by \(i\), \(kSi\) a direct summand  of \(kS\) as \((kS,kP)\)-bimodules, and then $V$ is a direct summand  of $kS\otimes_{kP}k\cong \Ind_P^S(k)$. Thus \(V\) has trivial source and has a vertex contained in \(P\).

Note that $\Res_P^S(V)=iV\oplus(1-i)V$ as \(kP\)-modules and the non-zero module \(iV=W\) is trivial on \(P\). For every \(Q<P\), 
\(\operatorname{Tr}_Q^P(w)=\sum_{x\in P/Q}xw=|P:Q|w=0\), so
\(W(P)=W\neq0\). By \cite[Theorem~2.2]{Wildon2009},
\(P\) is a vertex of \(V\). Moreover, \(V(P)\) is an indecomposable
projective \(k[N/P]\)-module, and its inflation to \(N\) is the
Green correspondent of \(V\). Since \(P\) is a Sylow
\(\ell\)-subgroup of \(S\), \(N/P\) is an \(\ell'\)-group. 
Thus \(V(P)\) is simple. By \cite[Lemma~7.4]{Wildon2009}, its lift over $\mathcal{O}$ and then inflation belongs to \(b\). By uniqueness of Green correspondence,   \(V\mapsto V(P)\) is injective on isomorphism classes of $kB$-simple module. Also, the source algebras of \(B\) and \(b\) are isomorphic by Lemma~\ref{lem-mod-split-corner}, so \(l(B)=l(b)\). Therefore, it is bijective.

Every simple \(kb\)-module is trivial on  \(P\), and thus determines a simple \(k[N/P]\)-module. Since \(N/P\) is an \(\ell'\)-group, this module corresponds to a unique character of \(\Irr(N/P)\), necessarily of \(\ell\)-defect zero. These characters give exactly the \(B\)-weights with the radical subgroup \(P\). Since \(P\) is abelian,  by \cite[Lemma 2.1]{Schulte2016},
every \(B\)-weight has radical subgroup conjugating to \(P\).
We complete the proof.
\end{proof}

The proof of \cite[Theorem A]{Schulte2016} shows that 
the blocks for \(5\leq\ell\mid\Phi_1(q)\Phi_2(q)\) have cyclic or maximal defect group. We consider the maximal-defect case as follows.
\begin{proposition}\label{prop-mod-split}
Assume that \(\ell\geq5\) divides \(q-1\). Let \(B\) be a $\ell$-block of  $S$ with maximal defect group $P$. Then there exists an $(\HH\times \Aut(S))_B$-equivalent bijection 
\[
 \Omega_B:\IBr_\ell(B)\longrightarrow\cW_\ell(B),\ V\longmapsto [P,V(P)],
\]
such that the corresponding characters satisfy the conditions \eqref{eq-ffz-block} and \eqref{eq-ffz-twist}.
\end{proposition}
\begin{proof}
Since \(\ell\mid q-1=\Phi_1(q)\),  the maximal-defect case comes from Lemma \ref{lem-mod-split-corner}. Corollary~\ref{lem-mod-split-sources} proves bijectivity and identifies the local character as a simple projective module for \(\N_S(P)/P\).  The construction uses only the Brauer quotient, 
so it is transported by the action of $(\HH\times \Aut(S))_B$.
Finally, the conditions \eqref{eq-ffz-block} and \eqref{eq-ffz-twist} are exactly  supplied by Proposition~\ref{lem-brauer}.
\end{proof}

\section{Principal blocks for primes dividing \texorpdfstring{$q+1$}{q+1}}\label{sec-principal}

In this Section, let $S=G_2(q)$, where $q=p^f\geq5$. Assume that $\ell\geq5$ and  $\ell\mid q+1$. Let $B_0$ be the principal $\ell$-block of $S$, and write $A=\Aut(S)$.  We use the compatible local
cyclotomic action in \cite[Sections 1-2]{FFZ2026}. That is, after fixing an embedding into an algebraic closure $\overline{\mathbb{Q}_\ell}$, an ordinary representation defined over $\mathbb{Q}_\ell$ has $\HH$-invariant character. This observation will be used without further comment.

Let $T=T_-$ be a maximal torus of order $(q+1)^2$. Write $P={\rm O}_\ell(T)$, $N=\N_S(P)$ and  $W=N/T\cong D_{12}$.
%The root characters are non-trivial on $P$ for $\ell\geq5$. 
Then it is clear that $\mathrm C_S(P)=T$.  Since $P$ is characteristic in $T$, this gives $\N_S(P)=\N_S(T)$ and  $N/T\cong W(G_2)$, which is the weyl group of the type $G_2$. The six $B_0$-weights are the inflation of the six elements in $\Irr(W)$ to $N/P$.

\subsection{The ordinary basic set}\label{X}
Let $\mathscr X=\bigl\{1,\ \mathrm{St},\ \phi'_{1,3},\ \phi''_{1,3},\ G_2[-1],\ G_2[1]\bigr\}$.
Then all characters in $\mathscr X$ are rational-valued. Indeed, their Frobenius eigenvalues are $1$, except for $G_2[-1]$, whose eigenvalue is $-1$(see \cite[\S98]{CHEVIEManual}). The rationality follows from the description of the fields of values of unipotent characters recalled in \cite[Introduction]{DudasMalle2024}.

\begin{lemma}\label{pri-lem-basic-set}
For  $\chi\in\mathscr X$, the restrictions $\chi^\circ$ form a basic set of the principal block $B_0$.  In particular, their decomposition matrix is a square integral unimodular matrix.
\end{lemma}

\begin{proof}
Let $w_0$ be the longest element of $W(G_2)$. We prove that the generic unipotent table gives
\begin{equation}\label{pri-eq-Rw0}
 R_{w_0}=1+\mathrm{St}-\phi'_{1,3}-\phi''_{1,3}
                 -2G_2[1]-2G_2[-1].
\end{equation}
Indeed, this identity can be checked directly from the $S_3$ Fourier
matrix displayed in the \textsc{CHEVIE} manual
\cite[\S98]{CHEVIEManual}.  In the row order
\[
 (1,1),(g_2,1),(g_3,1),(1,r),(1,\varepsilon),(g_2,\varepsilon),
 (g_3,\zeta_3),(g_3,\zeta_3^2),
\]
the four Weyl-group rows have matrix
\[
 F_{\mathrm{fam}}=\begin{pmatrix}
  1/6&1/2&1/3&1/3&1/6&1/2&1/3&1/3\\
  1/2&1/2&0&0&-1/2&-1/2&0&0\\
  1/3&0&2/3&-1/3&1/3&0&-1/3&-1/3\\
  1/3&0&-1/3&2/3&1/3&0&-1/3&-1/3
 \end{pmatrix}.
\]
Their values at the central element $w_0$ are
$(-2,2,-1,-1)$.  Multiplication gives
\[
 (-2,2,-1,-1)F_{\mathrm{fam}}=(0,0,-1,-1,-2,-2,0,0),
\]
and the two singleton families contribute $1+\mathrm{St}$.  This proves
\eqref{pri-eq-Rw0}, as claimed. Moreover, by the orthogonality of irreducible characters, we obtain 
$\langle R_{w_0},R_{w_0}\rangle=12=|W(G_2)|$.

Since $q\equiv-1\pmod\ell$ and $\ell\ge5$, we have that
\(q\not\equiv1\pmod\ell\) and \(q^2\equiv1\pmod\ell\). Thus, $d_\ell(q)=2$. We consider the pair $(\mathbf T,1)$, where 
\(\mathbf T\) is a \(\Phi_2\)-torus whose Sylow \(2\)-torus is itself. 
So $\Z^\circ(\mathbf T)_2=\mathbf T$ and $\C_{\mathbf G}\left(\Z^\circ(\mathbf T)_2\right)=\C_{\mathbf G}(\mathbf T)=\mathbf T$. This shows that \(\mathbf T\) is a \(2\)-split Levi subgroup. Then $(\mathbf T,1)$ is the standard $2$-Jordan-cuspidal
torus pair. Let $T=\mathbf{T}^F$. By \cite[Theorem~A(a)]{KessarMalle2015}, all irreducible constituents of $R_T^S(1)=R_{w_0}$ lie in one $\ell$-block.  Also,  $1$ is one of them, so this block is the principal block $B_0$.  Thus every element in $\mathscr X$ belongs to $B_0$.

The remaining four unipotent characters $\phi_{2,1}$, $\phi_{2,2}$, 
$G_2[\zeta_3]$, $G_2[\zeta_3^2]$ have respectively degrees
$q\Phi_2(q)^2\Phi_3(q)/6$, $q\Phi_2(q)^2\Phi_6(q)/2$, $q\Phi_1(q)^2\Phi_2(q)^2/3$, $q\Phi_1(q)^2\Phi_2(q)^2/3$.
Since $q\equiv-1\pmod\ell$, all factors in these formulae other than
$\Phi_2(q)^2=(q+1)^2$ are preprime to $\ell$. Note that $|S|_\ell=((q+1)^2)_\ell$, so these four characters have $\ell$-defect zero. Therefore, they does not belong to $B_0$.

The only bad primes for type $G_2$ are $2$ and $3$, and its algebraic center is trivial.  Thus $\ell\geq5$ is very good, including when $p=2$ and $\ell=5$. Toghther with \cite{GeckHiss1991}, all ten unipotent characters give an ordinary basic set for the union of unipotent $\ell$-blocks.  Decomposition numbers are block diagonal, so the preceding partition of those ten rows shows that precisely the six rows in $\mathscr X$ form a basic set for $B_0$.  Thus the restrictions of the characters in $\mathscr X$ form a
$\mathbb Z$-basis of $\mathbb Z\operatorname{IBr}(B_0)$, and the determinant of the corresponding decomposition submatrix is $\pm1$, which proves the final assertion.
\end{proof}

\subsection{The case \texorpdfstring{$p\neq3$}{p=/3}}\label{p=/3}
These following statements follow from the root formulas in \cite[Section 4.1]{Schulte2016}. All six characters in $\mathscr X$ are fixed by field automorphisms $F_p$. If $p=3$, the exceptional graph-field automorphism $\Gamma$ fixes $1,\mathrm{St},G_2[-1],G_2[1]$
and interchanges $\phi'_{1,3}$ and $\phi''_{1,3}$.  Moreover, the same action occurs on the six characters of $W$. That is, two linear characters and the two characters with dimension $2$ are fixed, and the remaining two linear characters are interchanged. 

We now consider  $p\ne 3$. Then $A=S\rtimes\langle F_p\rangle$ with $|A:S|=f$. The following result is useful to consider the action of $\HH$.
\begin{lemma}\label{lem-arithmetic}
Let \(\ell\geq5\) divide \(p^f+1\). Then $v_2(\operatorname{ord}_\ell(p))=v_2(f)+1$. 
Therefore, \(\HH\) fixes all roots of unity of \(2\)-power order
dividing \(|\Out(S)|\).
\end{lemma}
\begin{proof}
Let $d$ be the multiplicative order of \(p\) modulo \(\ell\). Since $p^f\equiv -1\pmod{\ell}$, we have $\operatorname{ord}_\ell(p^f)=2$, so $d/(d,f)=2$. Write $g=(d,f)$, so $d=2g$ and $g\mid f$. Then $p^g\equiv -1\pmod{\ell}$, hence $p^f=(p^g)^{f/g}\equiv (-1)^{f/g}\equiv -1$, which implies $f/g$ is odd. Thus $v_2(f)=v_2(g)$ and $v_2(d)=v_2(2g)=v_2(f)+1$. Thus $2^{v_2(f)+1}\mid \ell-1$. 
%The $2$-part of $\Out(G_2(p^f))$ has order $2^{v_2(f)}$ if $p\neq 3$, and $2^{v_2(f)+1}$ if $p=3$. 
Taking $\zeta$ of order dividing this number $2^{v_2(f)+1}$ and $\sigma\in\HH$ arbitrarily. Then $\zeta^\sigma=\zeta^{\ell^j}=\zeta$. We complete the proof.
\end{proof}

\begin{proposition}\label{7.3}
Let $B_0$ be the principal $\ell$-block of $S$. Assume that $p\ne3$. Then there exists an $(\HH\times \Aut(S))_{B_0}$-equivalent bijection 
\[
\Omega_{B_0}:\IBr_\ell(B_0)\longrightarrow \cW_\ell(B_0)
\]
such that the corresponding characters satisfy the conditions \eqref{eq-ffz-block} and \eqref{eq-ffz-twist}.
\end{proposition}
\begin{proof}
Since $A=S\rtimes\langle F_p\rangle$ and the group is adjoint, we apply  \cite[Theorem~7.5]{RSST2025} with $F=F_q$, $F_0=F_p$, and $r=f$.  The Frobenius eigenvalue of every character in $\mathscr X$ is $1$ or $-1$.  Since $d_\ell(q)=2$,  \cite[Lemma~8.1(a)]{RSST2025} supplies in $\mathbb Q_\ell$ the required $f$-th root of that eigenvalue.  Therefore,  every $\chi\in\mathscr X$ has an $\mathcal H_\ell$-invariant extension to $A$.

On the local side,  \cite[Lemma~8.6]{RSST2025}, for the $2$-split torus pair $({\bf T},1)$, gives a $\mathbb Q_\ell$-valued extension of every $\vartheta\in\Irr(W)$ to its inertia group in $\N_A(T)/T$.  
Note that $\N_A(T)=\N_A(P)$, the inflation gives an
$\mathcal H_\ell$-invariant extension of every weight character to its inertia group in $\N_A(P)$.

The unimodular matrix in Lemma~\ref{pri-lem-basic-set} has an odd entry in every column.  Its rows are $A$-invariant, real-valued, and possess the extensions just constructed.  By Lemma~\ref{lem-arithmetic}, the  group $\mathcal H_\ell$ fixes every
needed $2$-power linear character of $A/S$. Given $\eta\in\IBr_\ell
(B_0)$, we can find  a character $\chi\in\mathscr X$ such that the decomposition number $d_{\chi\eta}$ is odd. By
Lemma~\ref{lem-parity}, $\eta$ has an $\mathcal H_\ell$-invariant extension to $A$. Also, the basic-set matrix shows that all these Brauer characters are rational-valued.

Both $\IBr_\ell(B_0)$ and $\cW_\ell(B_0)$ have six elements and are pointwise fixed by $A\times\mathcal H_\ell$.  Choose any bijection $\Omega$ between them. Then it is block-preserving and $(\HH\times A)$-equivalent. Moreover, extensions of every element in $\IBr_\ell(B_0)$ and the corresponding weight character as above. Finally, together with Lemma~\ref{lem-block-adjust}, the conditions \eqref{eq-ffz-block} and \eqref{eq-ffz-twist} is satisfied.
\end{proof}

\subsection{The case with exceptional graph-field automorphisms in 
\texorpdfstring{$p=3$}{p=3}}
For the rest of the section, we assume that $p=3$. 
Let $\Gamma$ be the exceptional algebraic isogeny, normalized by
$\Gamma^2=F_3$ and $\Gamma^{2f}=F_q$. Write $\gamma$ for the restriction of $\Gamma$ to $S=\mathbf G^{F_q}$ of order $2f$. Let $A=S\rtimes\langle\gamma\rangle$ and $A_F=S\rtimes\langle\gamma^2\rangle=S\rtimes\langle F_3\rangle$. These statements are exactly the convention in \cite[Lemma~4.7 and Proposition~4.8]{Schulte2016}.

\subsubsection{Extensions of global characters}
\begin{lemma}\label{extend}
Let \(H\unlhd G\) such that \(G/H=\langle tH\rangle\) is cyclic with order \(m\), and let \(\mathbb K\) be a field. Assume that $\rho$ is a \(G\)-invariant absolutely irreducible \(\mathbb K\)-representation of $H$. Choose \(J\in\operatorname{GL}_n(\mathbb K)\) such that \(J\rho(h)J^{-1}=\rho(tht^{-1})\) for any $h\in H$. Then there exists \(c\in \mathbb K^\times\) such that 
\[J^m=c\rho(t^m).\] 
Moreover, \(\rho\) extends to a \(\mathbb K\)-representation of \(G\) if and only if \(c\in(\mathbb K^\times)^m\). In this case, every such extension is obtained by \(\widehat\rho(t)=dJ\), where \(d\in \mathbb K^\times\) satisfies \(d^m=c^{-1}\). 
\end{lemma}
\begin{proof}
Since $J^m\rho(h)J^{-m}=\rho(t^mht^{-m})$, Schur lemma yields \(J^m=c\rho(t^m)\) for some \(c\in \mathbb K^\times\). Note that every conjugation by \(t\) is a scalar multiple of \(J\). Thus \(\rho\) has an extension over \(\mathbb K\) if and only if there is some \(d\in \mathbb K^\times\) such that \((dJ)^m=\rho(t^m)\), equivalently, \(d^mc=1\). We are done. 
\end{proof}
\begin{lemma}\label{Extensions of global characters1}
Keep $\mathscr X$ as in Section \ref{X}. Then every 
$\chi\in\mathscr X-\{G_2[1],G_2[-1]\}$ has $\mathbb Q_\ell$-valued extensions to $A_\chi$.
\end{lemma}
\begin{proof}
For $\chi=1$ or $\St$, it follows from \cite[Proposition~4.1(b)]{DudasMalle2024}  that $\chi$ has a rational-valued extension to $A$.  Note that  $\phi'_{1,3}$ and $\phi''_{1,3}$ are swapped by \(\gamma\), so their inertia group is 
$A_F$ in $A$. We apply \cite[Theorem~7.5 and Lemma~8.1(a)]{RSST2025} to $A_F$, then they have $\mathbb Q_\ell$-valued extensions to $A_F$. 
\end{proof}
For the remaining cuspidal characters $G_2[1]$ and $G_2[-1]$,
they are fixed by $A$. To extend them to the group containing 
$\gamma$, we cannot simply replace the ordinary Frobenius $F_0$
in \cite[Theorem~7.5]{RSST2025} with the exceptional isogeny
$\Gamma$. Therefore, we  will handle respectively  the odd and even cases of $f$.
\begin{lemma}\label{Extensions of global characters2}
Assume that $f$ is odd.  Then every $\chi\in\{G_2[1],G_2[-1]\}$ has an $\mathcal H_\ell$-invariant extension to $A$.
\end{lemma}
\begin{proof}
Since $f$ is odd, $A/S\cong C_{2f}\cong C_2\times C_f$, where 
two factors generated by  $\gamma^f$ and $\gamma^2$, respectively.  
\cite[Proposition~4.1(b)]{DudasMalle2024} gives a rational-valued extension to $S\rtimes\langle\gamma^f\rangle$ of $G_2[-1]$, and an extension of $G_2[1]$ with character field $\mathbb Q(\sqrt{-3})$.
Since $3^f\equiv-1\pmod\ell$, we obtain $(-3)^f\equiv1\pmod\ell$.
Also, $f$ is odd, so $-3$ has odd order in $\mathbb F_\ell^\times$ and it is a square. Then Hensel's lemma  gives that there exists a \(u\in\mathbb Z_\ell\) satisfying \(u^2=-3\). Thus we obtain
$\sqrt{-3}\in\mathbb Q_\ell$. Together with \cite[Lemma 2.2]{RSST2025},
$\sqrt{-3}$ is $\HH$-fixed. So every character $\chi\in
\{G_2[1],G_2[-1]\} $ has a $\HH$-valued extension to $A_1=S\rtimes \langle\gamma^f\rangle$.

Every $\chi$ has a unique real-valued extension to the odd-order subgroup $A_2=S\rtimes\langle\gamma^2\rangle$. Indeed, by Gallagher theorem, its extensions form a torsor under the cyclic group $\langle\gamma^2\rangle\cong C_f$, and complex conjugation has exactly one fixed point on this torsor.  Now, the graph extension to $A_1$ and this real-valued field extension to  $A_2$  are both $\mathcal H_\ell$-invariant. Note that such $\chi$ are $A$-invariant and that its extension to $A$ exists because $A/S$ is cyclic.  So by \cite[Lemma~7.1]{RSST2025}, every such $\chi$ has an  extension to $A$.  If $\sigma\in\mathcal H_\ell$, then there exists a linear character $\lambda\in\Irr(A/S)$ such that $\widehat\chi^\sigma=\lambda\widehat\chi$. By the rationality on $A_1$ and the uniqueness of the extension on $A_2$, $\lambda$ is trivial on both direct factors, and then 
$\lambda=1$.  Thus $\chi$ has an $\mathcal H_\ell$-invariant extension to $A$.   
\end{proof}

\begin{lemma}\label{Extensions of global characters3}
Assume that $f$ is even. Then every $\chi\in\{G_2[1],G_2[-1]\}$ has an $\mathcal H_\ell$-invariant extension to $A$.
\end{lemma}
\begin{proof}
Let $f=2^a u$, where $a\geq1$ and $u$ is odd. Write $x=3^u$. Then 
\(q=x^{2^a}\) since $p=3$. Choose a prime $r\mid\Phi_6(x)=x^2-x+1$. Note that
$\Phi_6(x)\equiv1\pmod 3$, so $r\geq5$. Also, $x^3+1=(x+1)(x^2-x+1)$
impales  $x^3\equiv-1\pmod r$, and then the order of \(x\) in the multiplicative group \(\mathbb F_r^\times\) is $6$. In particular,
$6\mid r-1$ and $r\geq7$.

Since \(q=x^{2^a}\), we obtain $r\mid\Phi_3(q)=q^2+q+1$. 
In fact, $e_r(q)=3$, and then \(r\neq\ell\) because $e_\ell(q)=2$. 
For the fixed-point group $R=\mathbf G^{\Gamma^u}\cong{}^2G_2(x)$, 
since  $(\Gamma^u)^{2^{a+1}}=F_q$, $R$ is contained in $S=\mathbf{G}^{F_q}$, $\gamma^u$ fixes $R$ pointwise, and  $|R|=x^3(x^3+1)(x-1)$. We next claim that if $P_r\in\Syl_r(R)$, then $P_r\in\Syl_r(S)$. Since $|S|=q^6(q-1)^2(q+1)^2\Phi_3(q)\Phi_6(q)$, and  only \(\Phi_3(q)\) is divisible by \(r\). Thus $|S|_r=\Phi_3(q)_r$.
On the other hand, since \(e_r(x)=6\), we have $r\nmid x(x-1)(x+1)$,
and then by the order $|S|$, we have  $|R|_r=\Phi_6(x)_r$. 
Since \(r\nmid q-1\), the lifting the exponent gives
\begin{equation*}
 v_r(\Phi_3(q))=v_r\!\left(\frac{x^{3\cdot2^a}-1}{x^{2^a}-1}\right)
   =v_r((x^6)^{2^a-1}-1)=v_r(x^6-1)+v_r(2^{a-1})=v_r(\Phi_6(x)),
\end{equation*}
where the last equality because \(r\) is an odd prime.
Thus $|R|_r=|S|_r$, as claimed.

Let $A_2=S\rtimes\langle\gamma^u\rangle$.  Then
$A_2/S\cong C_{2^{a+1}}$ and $r\nmid|A_2:S|$.  Since \(\gamma^u\) fixes \(R\) pointwise, it  centralizes  \(P_r\). Then $\langle\gamma^u\rangle\leq \C_{A_2}(P_r)$, and thus $A_2=S\C_{A_2}(P_r)$.  Taking the Weyl element $w=(st)^2$, the same Fourier matrix used in \eqref{pri-eq-Rw0} has character value vector $(-1,-1,1,1)$, whose product with the displayed
matrix is $(0,-1,0,0,1,0,-1,-1)$. Thus
\begin{equation*}
 R_w=1+\mathrm{St}-\phi_{2,2}+G_2[1]-G_2[\zeta_3]-G_2[\zeta_3^2].
 %\label{pri-eq-Rw3}
\end{equation*}

Similar to the part proof of  Lemma \ref{pri-lem-basic-set}. 
Note that the  \(F\)-stable maximal torus \(\mathbf T_w\) associated with $w$ satisfies $|\mathbf T_w^F|=\Phi_3(q)$. This torus  is a \(\Phi_3\)-torus, so $\C_{\mathbf G}\bigl(Z^\circ(\mathbf T_w)_3\bigr)=
\C_{\mathbf G}(\mathbf T_w)=\mathbf T_w$. This shows  that \(\mathbf T_w\) is a \(3\)-split Levi subgroup. Therefore, $(\mathbf T_w,1)$ is the standard $3$-Jordan cuspidal torus pair. By \cite[Theorem~A(a)]{KessarMalle2015}, all constituents of $R_w$ in one $r$-block, and that it is the principal $r$-block because it contains $1$.  Thus
$G_2[1]$ belongs to the principal $r$-block.  By \cite[Lemma~4.2]{DudasMalle2024}, this yields a rational-valued extension of $G_2[1]$ to $A_2$.

Let $A_3=S\rtimes\langle\gamma^{2^{a+1}}\rangle$. Then 
$A_3/S\cong C_u$ has odd order.  Since $G_2[1]$ is  $A_2$ and $A_3$-invariant, it is $A(=A_2A_3)$-invariant. Moreover, it extends to $A$ since $A/S$ is cyclic. Similar to the second part proof of Lemma \ref{Extensions of global characters2}, $G_2[1]$ has also a unique real-valued extension to $A_3$, and then  $G_2[1]$ has an $\mathcal H_\ell$-invariant extension to $A$.

Next, we consider the character $\chi=G_2[-1]$. Note that
$\chi(1)=q(q-1)^2\Phi_3(q)/2$. Since \(r\geq7\) and \(e_r(q)=3\),
we have $\chi(1)_r=\Phi_3(q)_r=|S|_r$. Thus  \(\chi\) has $r$-defect zero. We will give a geometric construction below provides another extension method for $\chi$. 
Let $s,t$ be the two simple reflections, interchanged by
$\Gamma$, and let $F=F_q$.  Write
\[
X_{s,t}=\{(B_0,B_1)\mid (B_0,B_1)\in\mathcal O_s,(B_1,F(B_0))\in\mathcal O_t\}.
\]
Then it corresponds to the usual Coxeter Deligne-Lusztig variety \(X(st)\), and we have \(\dim X_{s,t}=2\). Here, \(\mathcal O_s, \mathcal O_t\) denotes the orbit in the flag variety \(\mathcal B\times\mathcal B\) with relative position \(s,t\). On the other hand, the cyclic shift (see \cite[Definition 3.1.5]{DigneMichelRouquier2007}) gives
\[
C_{t,s}:X_{t,s}\longrightarrow X_{s,t},\
(B_0,B_1)\longmapsto(B_1,F(B_0)),
\]
and the analogous $C_{s,t}$ satisfies
$C_{t,s}C_{s,t}=F$. Composing these two maps yields
\[D=C_{t,s}\circ\Gamma: X_{s,t}\longrightarrow X_{s,t},
\]
and it  satisfies, directly on flags, $D^2=FF_3$, $D^{2f}=F^{f+1}$ and $D\circ g=\Gamma(g)\circ D$ for any $g\in S$. By \cite[Proposition~3.1.6]{DigneMichelRouquier2007}, the cyclic shift $C_{t,s}$ induces an equivalence of \'{e}tale sites, and by
\cite[Proposition~3.1.8]{DigneMichelRouquier2007}, an isogeny commuting with $F$ induces the corresponding compact-cohomology isomorphism. Therefore, $D$ gives an invertible $\mathbb Q_\ell$-linear operator on compactly supported cohomology. 

Let $V=H^2_c(X_{s,t},\mathbb Q_\ell)_{-q}$ denote the generalized $(-q)$-eigenspace of $F$. That is, 
\[ V=\ker\left(F^*+qI:H_c^2(X_{s,t},\mathbb Q_\ell)\rightarrow
H_c^2(X_{s,t},\mathbb Q_\ell)\right)
\]
and $F^*|_V=-qI_V$.
The formula in \cite[Example~5.6]{DudasLectures2017} contains $G_2[-1]$ with coefficient $1$ in $R_{st}$.  By  \cite[Theorem~6.3]{DudasLectures2017} and its proof, 
a cuspidal constituent occurs only in middle degree and the relevant Frobenius eigenspaces are irreducible and pairwise non-isomorphic. 
Here, the Frobenius root of $\chi$ is $-1$ (see \cite[\S98]{CHEVIEManual}) and $\dim X_{s,t}=2$, so the Frobenius eigenvalue is
$-q$. It follows from \cite[Theorem 6.1 and Section 7.3]{Lusztig1976}
that this space $V$ realizes \(\chi\) exactly and is irreducible. Therefore, \(V\) is an absolutely irreducible \(\mathbb Q_\ell[S]\)-module affording $\chi$.

Note that \(DF=FD\), so $D^*$ and $F^*$ commute, and thus $D^*$ preserves the space $V$. Let $\rho(g)=(g^{-1})^*$, where $g\in S$.
Let $U=D^*|_V$. Since  $D\circ g=\gamma(g)\circ D$, which is equivalent to $D\circ\gamma^{-1}(g^{-1})=g^{-1}\circ D$. So
$U\rho(g)U^{-1}=\rho(\gamma^{-1}(g))$. Therefore, \(U\) corresponds to an outer generator $\delta=\gamma^{-1}$. It generates the  group \(\langle\gamma\rangle\), so we construct an extension of $\chi$ using \(\delta\).

Since $D^{2f}=F^{f+1}$ and $F^*|_V=-qI_V$, we obtain 
$U^{2f}=(-q)^{f+1}I_V$. Write $f=\ell^b m$ with $(m,\ell)=1$.  Since $3^f=q\equiv-1\pmod\ell$, we have $3^m\equiv-1\pmod\ell$. 
Considering the polynomial $h(X)=X^{2m}-(-3^m)^{-(f+1)}$, since $\ell\ne 3$, $h(X)\in\mathbb Z_\ell[X]$, and then it has the simple root $1$ modulo $\ell$.  Hensel lemma shows that there exists a $d\in\mathbb Q_\ell^\times$ such that $d^{2m}=(-3^m)^{-(f+1)}$. 
Since $\ell^b$ is odd, we obtain $d^{2f}=(-q)^{-(f+1)}$. Therefore, 
by Lemma \ref{extend}, it is easy to verify that $g\mapsto\rho(g)$ and $\gamma^{-1}\mapsto dU$ define a $\mathbb Q_\ell$-representation of $A$, and its character $\widehat \chi$ is a $\mathbb Q_\ell$-valued extension of $\chi$ to $A$. Together with \cite[Notation 2.1]{RSST2025}, $\chi$ has an $\mathcal H_\ell$-invariant
extension $\widehat\chi$ to $A$. We complete the proof.
\end{proof}

\subsubsection{Extensions of local characters}
Let $\widehat{N}=\N_{A}(P)$, $L=\widehat{N}/T$ and $W=N/T$.
Here, \(N=\N_S(P)=\N_S(T)\),  \(T\unlhd\widehat N\) because \(T=\C_S(P)\) and \(\widehat N\) normalizes \(P\). 
Note that  $W\cong D_{12}=\langle r,s\mid r^6=s^2=1,\ srs=r^{-1}\rangle$, and  that $w_0=r^3$ is its central involution.

Now, we will give the structure of $L$ as following using some facts of \cite[Sections 4.1.1 and 4.1.2]{Schulte2016}. Taking the representative \(v_2\) of the longest element satisfying
$v_2^2=1$ and $v_2tv_2^{-1}=t^{-1}$ for $t\in\mathbf T$.
Then the non-split torus $T_-={\bf T}^{v_2F_q}$, and the restriction $\gamma_-$ of the exceptional isogeny $\Gamma$ to $S_-:={\bf G}^{v_2F_q}$ satisfies $\gamma_-^{2f}=v_2$. We may choose a lift $\tau=\gamma_-T_-$ of the exceptional outer automorphism in $L$,
and then 
\[
\tau^{2f}=v_2T_-=w_0=r^3
\]
Moreover, we take simple roots \(a,b\), and let
$s=n_a(1)T_-$, $t=n_b(1)T_-$, and $r=st$. \cite[Lemma 4.7]{Schulte2016} gives $\gamma_-(n_a(1))=n_b(1)$ and  $\gamma_-(n_b(1))=n_a(1)$. Then we obtain 
\[
\tau s\tau^{-1}=t=sr,\quad\text{and}\quad \tau r\tau^{-1}=ts=(st)^{-1}=r^{-1}
\]
Therefore, we have
\begin{equation}\label{L}
L=
\left\langle r,s,\tau\ \middle|\
r^6=s^2=1, srs=r^{-1}, \tau r\tau^{-1}=r^{-1},
\tau s\tau^{-1}=sr, \tau^{2f}=r^3
\right\rangle.    
\end{equation}

\begin{lemma}\label{W}
Every $\chi\in\Irr(W)$ has a $\mathbb{Q}_\ell$-valued extension to $L_\chi$.
\end{lemma}
\begin{proof}
Note that $W$ has four  ordinary linear characters and two  characters with degree $2$. For $\chi\in\Irr(W)$, we next will construct an extension of $\chi$ to $L_\chi$.

Since  $srs=r^{-1}$, the image of \(r\) in a one-dimensional representation must equal to its inverse, and then it can only be \(\pm1\). Thus the four linear characters may be written as 
$\lambda_{\varepsilon,\delta}(r)=\varepsilon$ and 
$\lambda_{\varepsilon,\delta}(s)=\delta$, where $\varepsilon,\delta\in\{\pm1\}$. By \eqref{L}, we have  $\lambda_{\varepsilon,\delta}^{\,\tau}
= \lambda_{\varepsilon,\varepsilon\delta}$. When \(\varepsilon=1\), $\lambda_{1,1}$ and $ \lambda_{1,-1}$ are $\tau$-fixed individually, and $\lambda_{1,\delta}(w_0)=\lambda_{1,\delta}(r^3)=1$. Thus
we define  $\widehat\lambda_{1,\delta}(\tau)=1$.
Clearly, it is a rational-valued extension of $\lambda_{1,\delta}$ to $L$.

When \(\varepsilon=-1\), $\lambda_{-1,1}^{\,\tau}=\lambda_{-1,-1}$,
so the two characters are swapped. Their inertia group in $L$ is $L_0=\langle W,\tau^2\rangle$. We may verify from \eqref{L} that \(\tau^2\) centralizes \(W\). Note that $(\tau^2)^f=w_0$. We define $\widehat\lambda_{-1,\delta}(\tau^2)=\zeta$ such that $\zeta^f=-1$ because $\lambda_{-1,\delta}(w_0)=(-1)^3=-1$. 
If $f=2^a u$ with $u$ odd, then we may take $\zeta$ to be a primitive $2^{a+1}$-th root of unity.  Since $\ell\mid3^f+1$,
$e_\ell(3)/\gcd(e_\ell(3),f)=2$. If the $2$-part of $e_\ell(3)$ is $2^b$, then we obtain $b-\min(b,a)=1$. 
This forces $b=a+1$, and thus $2^{a+1}\mid \operatorname{ord}_\ell(3)\mid\ell-1$. 
For an odd prime \(\ell\), \(\mathbb Q_\ell\) contains all \((\ell-1)\)-th roots of unity, so $2^{a+1}\mid\ell-1$ guarantees that the required \(\zeta\) exists in \(\mathbb Q_\ell\).
Thus  $\widehat\lambda_{-1,\delta}$ is a $\mathbb Q_\ell$-valued extension of $\lambda_{-1,\delta}$ to $L_0$.

For the first two-dimensional character of $W$, we take 
$R=\left(\begin{smallmatrix} 0&-1\\ 1&1\end{smallmatrix}\right)$ and
$S_0=\left(\begin{smallmatrix} 0&1\\1&0\end{smallmatrix}\right)$. Define $\rho_-(r)=R$ and $\rho_-(s)=S_0$. The computation yields $R^3=-I_2$, $R^6=I_2$, $S_0^2=I_2$ and $S_0RS_0=R^{-1}$. Thus this defines an irreducible  representation $\rho_-$ of \(W\), and it satisfies $\rho_-(w_0)=-I_2$.
To consider the extension of $\rho_-$, we need to find the matrix $J$ that realizes \(\tau\). Equivalently, by \eqref{L} we need to find $J_-$ that satisfies $J_-^2=3I_2$, $J_-RJ_-^{-1}=R^{-1}$ and $J_-S_0J_-^{-1}=S_0R$. Indeed, it can be taken as $J_-=\left(\begin{smallmatrix}-1&-2\\-1&1\end{smallmatrix}\right)$.
Let $f=\ell^b m$ with $\ell\nmid m$. Then $\ell|3^f+1$ gives $\ell|3^m+1$. So Hensel lemma gives $y\in\mathbb Q_\ell$ with $y^{2m}=-3^m$. Let $d=y/3$. Then $d^{2f}=-3^{-f}$, and then by Lemma \ref{extend}, we define $\widehat\rho_-(\tau)=dJ_-$. Also, we have $\widehat\rho_-(r)=R$ and $\widehat\rho_-(s)=S_0$. Therefore, it is easy to verify that $\widehat\rho_-$ is  a \(\mathbb Q_\ell\)-valued extension of $\rho_-$ to $L$.

For the other two-dimensional character $\rho_+$ replace $R$ by $-R$ and take $J=\left(\begin{smallmatrix}1&0\\-1&-1\end{smallmatrix}\right)$. Then $J^2=I_2$, $J(-R)J^{-1}=(-R)^{-1}$, $JS_0J^{-1}=S_0(-R)$, and $\rho_+(w_0)=I_2$. We define $\widehat\rho_+(\tau)=J$. Similarly, it is  a \(\mathbb Q_\ell\)-valued extension of $\rho_+$ to $L$. We are done.
\end{proof}

\begin{corollary}\label{W1}
Let $B_0$ be the principal block of $S$. Then every $B_0$-weight character has an $\mathcal H_\ell$-invariant extension to its inertia group in $\widehat N$. 
\end{corollary}
\begin{proof}
By Lemma \ref{W}, every $\chi\in\Irr(W)$ has a $\mathbb{Q}_\ell$-valued extension to $L_\chi$. Together with \cite[Notation 2.1]{RSST2025}, these extensions are $\HH$-invariant. Consequently,  every $B_0$-weight character has an $\HH$-invariant extension to its inertia group in $\widehat N$.
\end{proof}

\subsubsection{The proof for \texorpdfstring{$p=3$}{p=3}}
\begin{proposition}\label{p=3}
Let $B_0$ be the principal $\ell$-block of $S$. Assume that $p=3$. Then there exists an $(\HH\times \Aut(S))_{B_0}$-equivalent bijection 
\[
\Omega_{B_0}:\IBr_\ell(B_0)\longrightarrow \cW_\ell(B_0)
\]
such that the corresponding characters satisfy the conditions \eqref{eq-ffz-block} and \eqref{eq-ffz-twist}.
\end{proposition}
\begin{proof}
For any  $\chi\in\mathscr X$ and any $f$, Lemmas \ref{Extensions of global characters1}-\ref{Extensions of global characters3} show that every $\chi\in\{1,\St,G_2[1], G_2[-1]\}$ is $\gamma$-invariant and has an $\mathcal H_\ell$-invariant extension to $A$. Moreover,  $\gamma$ exchanges $\phi'_{1,3}$ and $\phi''_{1,3}$, and they have  $\mathbb{Q}_\ell$-valued extensions to their inertia group $A_F=S\rtimes \langle\gamma^2\rangle$ in $A$. Let $\mathscr Y=\IBr_\ell(B_0)$ be corresponding to the set $\mathscr X\subseteq \Irr(B_0)$ in Lemma~\ref{pri-lem-basic-set}. Then  $\chi^\circ=\sum_{\eta\in\mathscr Y}d_{\chi\eta}\eta$ and write $D=(d_{\chi\eta})_{\chi\in\mathscr X,\eta\in\mathscr Y}$. Since  $\chi$ is rational-valued,  $\eta$ is $\HH$-invariant and real-valued.

Let $P_{\mathscr X}$ and $P_{\mathscr Y}$ be the corresponding permutation matrices via the actions of $\gamma$ on the sets $\mathscr X$ and $\mathscr Y$. Then  $P_{\mathscr X}D=DP_{\mathscr Y}$. Also, for the matrix $D$, we write $\overline D=D\bmod2$. Since
the determinant of $D$ is $\pm1$, the determinant of $\overline D$ is trivial in $\mathbb F_2$. Thus $\overline D$ gives an isomorphism of permutation $\mathbb F_2[\langle \gamma\rangle]$-modules $\mathbb F_2[\mathscr Y]\cong \mathbb F_2[\mathscr X]$. Note that $\gamma$ has order $2f$, so it is easy to verify that $|\mathscr Y^{\langle \gamma\rangle}|=|\mathscr X^{\langle \gamma\rangle}|=4$.
Let $D_0=(d_{\chi\eta})_{\chi\in\mathscr X^{\langle \gamma\rangle},\eta\in\mathscr Y^{\langle \gamma\rangle}}$, and
write $\overline{D_0}=D_0\bmod2$. Then we next claim that for every 
\(\eta\in\mathscr Y^{\langle \gamma\rangle}\), there exists some \(\chi\in\mathscr X^{\langle \gamma\rangle}\) such that $d_{\chi,\eta}$ is odd.  The isomorphism of $\mathbb F_2[\langle\gamma\rangle]$-modules induced by $\overline{D}$ descends to an isomorphism  of the spaces of the two permutation modules
\[
\ker((1+\gamma)\cdot \mathscr Y)/{\rm im}((1+\gamma)\cdot \mathscr Y)\cong \ker((1+\gamma)\cdot \mathscr X)/{\rm im}((1+\gamma)\cdot \mathscr X).
\]   
With respect to the bases given by all $\gamma$-fixed points, its the induced matrix is  $\overline{D_0}$, which has the determinant $1$. Therefore, for each fixed column $\eta\in \mathscr Y^{\langle \gamma\rangle}$ has an odd entry in a fixed row $\chi\in \mathscr X^{\langle \gamma\rangle}$, as claimed.

Now, by Lemma~\ref{lem-parity}, every $\gamma$-invariant Brauer character $\eta_j\ (j=1,2,3,4)$ has an $\mathcal H_\ell$-invariant extension to $A$.  For the Brauer character pair $\{\eta_5,\eta_6\}$, we work in $A_F$. Since $\chi_i\ (i=1,2,...,6)$ is $A_F$-invariant and all members of $\overline{D}$ are contained in $\mathbb F_2$, the unimodularity of $D$(see Lemma~\ref{pri-lem-basic-set}) shows that its each column has an odd entry. By the same lemma,  they have $\mathcal H_\ell$-invariant extensions to $A_F$, respectively.

For $B_0$-weight characters, they come from six elements in $\Irr(W)$ in Corollary \ref{W1}. By Lemma \ref{W} and its proof, we can match the pairs $\{\eta_5,\eta_6\}\leftrightarrow\{\lambda_{-1,1},\lambda_{-1,-1} \}$, and  choose any bijection
between  $\mathscr Y^{\langle \gamma\rangle}$ and $\{ \lambda_{1,1},\lambda_{1,-1},\rho_+,\rho_-\}$. This gives a block-preserving  bijection between $\IBr_\ell(B_0)$ and $\cW_\ell(B_0)$, and it is $(\HH\times A)$-equivalent.  Note that all elements in $\IBr_\ell(B_0)$ and $B_0$-weight characters are real-valued. Also, $\ell$ is odd by the proof of Lemma \ref{W}. So by Lemma~\ref{lem-block-adjust},  every matched element  establishes the conditions \eqref{eq-ffz-block} and \eqref{eq-ffz-twist}. We are done.
\end{proof}

\section{Non-principal blocks for primes dividing \texorpdfstring{$q+1$}{q+1}}\label{sec-toral}
In this Section, let \(S=G_2(q)\), where \(q=p^f\geq5\), let
\(\ell\geq5\) divide \(q+1\), and let \(\mathbf T\) be an \(F\)-stable maximal torus of type $T_-$. As at the beginning of Section \ref{sec-principal}, we write 
\begin{equation} \label{tor-eq-1}
 T:=\mathbf T^F\simeq C_{q+1}\times C_{q+1},\quad
 P={\rm O}_\ell(T),\quad
 N=\N_S(P)=\N_S(T),\quad
 W=N/T\simeq D_{12}.
\end{equation}
Moreover, \(\C_S(P)=T\).  Write \(w_0\) for the central involution of \(W\). It acts on \(T\) by inversion.

For $\eta\in\Irr(T_{\ell'})$, we inflate it to \(T\) via the projection \(T\to T_{\ell'}\), and obtain $\theta=1_P\otimes\eta\in\Irr
(T)$. Thus $P\leq\ker(\theta)$, and the order of \(\theta\) is coprime to \(\ell\). Write $b_\theta$ for the $\ell$-block  of 
\(T\) labeled by \(\theta\) because \(\theta\) is only  in this block whose order is coprime to \(\ell\). Let $W_\theta=N_\theta/T$. Note that \(\theta\) corresponds to an $\ell'$-semisimple element $s$ via the duality, and that this correspondence preserves orders and is compatible with the action of the Weyl group. So $W_\theta\cong \C_W(s)$. 

By \cite[Sections 4.1.1 and 4.1.2]{Schulte2016}, we may write \(s=(z_1,z_2,z_3)\) with \(z_1z_2z_3=1\), and $W$ is generated by coordinate permutations $(z_1,z_2,z_3)\mapsto (z_{\pi(1)},z_{\pi(2)},z_{\pi(3)})$ and simultaneous inversion $(z_1,z_2,z_3)\mapsto(z_1^{-1},z_2^{-1},z_3^{-1})$.
Therefore,  the possibilities for \(W_\theta\) are
\[
D_{12},\ C_2\times C_2,\ S_3,\ C_2,\ 1.
\]
Here, the first case is the principal block $B_0$, which is handled by Section \ref{sec-principal}.  This section will handle the other four possibilities.

\begin{lemma}\label{tor-block-input}
Keep the notations as above. Then there exists a unique \(\ell\)-block \(B_\theta\) of \(S\) containing every irreducible constituent of \(R_{\mathbf T}^{\mathbf G}(\theta)\) such that it has defect group \(P\), and that $(P,b_\theta)$ is a \(B_\theta\)-Brauer pair. Moreover, every \(B_\theta\)-weight is \(S\)-conjugate to one with radical subgroup \(P\).
\end{lemma}
\begin{proof}
Let \(e=e_\ell(q)\). Then by our assumptions, \(e=2\). Moreover, the torus \(\mathbf T\) is an \(e\)-split Levi subgroup and \((\mathbf T,\theta)\) is an \(e\)-Jordan cuspidal pair(see \cite[Definition 2.1]{KessarMalle2015}). The pair is also \(e\)-Jordan quasicentral(see \cite[Definition 2.12]{KessarMalle2015}) because \(\theta\) is linear on \(T\).  Therefore, \cite[Theorem~A(a)]{KessarMalle2015}  gives the unique block \(B_\theta\) containing all constituents of \(R_{\mathbf T}^{\mathbf G}(\theta)\).  Since \(\ell\) is good for \(G_2\), \cite[Theorem~A(e)]{KessarMalle2015} shows that 
$(\mathbf T,\theta)$ gives the corresponding parametrisation of such block $B_\theta$.

Since \(C_{\mathbf G}(P)=\mathbf T\), by \cite[Lemma~3.9]{KessarMalle2015}, $(P,b_\theta)$ is a \(B_\theta\)-Brauer pair. Note that the  \(\ell\)-part of \(|S|\) is \(((q+1)^2)_\ell=|P|\) because $\ell\mid q(q-1)\Phi_3(q)\Phi_6(q)$ by $q-1\equiv-2 \pmod \ell$. Then \(P\) is a Sylow \(\ell\)-subgroup of \(S\),
and thus it is a defect group of \(B_\theta\). Finally, since $P$ is abelian, by \cite[Lemma 2.3]{Schulte2016},  every \(B_\theta\)-weight has radical subgroup conjugate to \(P\). We are done.
\end{proof}

\begin{lemma}\label{tor-full-series}
Keep the notations as above.  Then the Lusztig series \(\mathcal E(S,s)\) lies in the block \(B_\theta\), and its restrictions to the \(\ell\)-regular elements form a basic set for \(B_\theta\). Moreover, in the non-principal block cases, the series and the 
\(B_\theta\)-weights have the following cardinalities:
\begin{equation}\label{tor-eq-4}
\begin{array}{c|c|c|c}
\hline
 W_\theta & \C_{\mathbf G^*}(s)&
 |\mathcal E(S,s)|&|\cW_\ell(B_\theta)|\\ \hline
 C_2\times C_2&A_1\times A_1&4&4\\
 S_3&{}^2A_2&3&3\\
 C_2&A_1&2&2\\
 1&1&1&1\\
\hline 
\end{array}
\end{equation}
\end{lemma}
\begin{proof}
From \cite[Section 4.2.2]{Schulte2016}, note that the centralizer $\mathbf{C}:=\C_{\mathbf G^*}(s)$ has the four cases $A_1\times A_1$, ${}^2A_2$, the product of $A_1$ and a central torus, and the torus $C_{q+1}\times C_{q+1}$. Write $C=\mathbf{C}^{F^*}$, and note
that $\mathbf{C}$ is connected. By Jordan decomposition, there exists a bijection between \(\mathcal E(S,s)\) and \(\mathcal E(C,1)\) which is the set of unipotent characters of $C$.

For rank-one centralizers $C$, the central torus does not increase the number of unipotent characters, so we write $\mathcal E(C,1)=\{1_C,\St_C\}$. The chosen torus $\mathbf T^*$ is non-split on its 
component \(A_1\), thus $R_{\mathbf T^*}^{\mathbf C}(1)=1_C-\St_C$. 
For \(A_1\times A_1\), the four unipotent characters are labeled by the two components as $1, \St_1,\St_2, \St_1\St_2$. Thus
$R_{\mathbf T^*}^{\mathbf C}(1)=1-\St_1-\St_2+\St_1\St_2$.
For the last case, the unique unipotent character is $1_C$,
and then $R_{\mathbf T^*}^{\mathbf C}(1)=1_C$. For ${}^2A_2$, 
$C$ has three unipotent characters $1_C,\rho_{21},\St_C$ with degrees $1, q(q-1),q^3$.

Write \(R:=R_{\mathbf T^*}^{\mathbf C}(1)\). Deligne-Lusztig orthogonality gives $\langle R,1_C\rangle=1$, $ \langle R,\St_{C}\rangle=-1$ and $\langle R,R\rangle=
\left|\N_C(T^*)/T^*\right|=6$, so the square of the remaining coefficient is \(4\), and thus it is non-zero. From these statements, all elements of \(\mathcal E(S,s)\) are  irreducible constituents of $R_{\bf T}^{\bf G}(\theta)$. By Lemma \ref{tor-block-input}, \(\mathcal E(S,s)\) is contained in $B_\theta$.
 
By \cite{GeckHiss1991},  the set \(\{\chi^\circ\mid\chi\in\mathcal E(S,s)\}\) is a basic set for the union \(\mathcal E_\ell(S,s)
:=\bigcup_{t}\mathcal E(S,st)\), where $t\in C$ runs over all $\ell$-elements. Since every $\chi\in\Irr(B_\theta)$, the restriction $\chi^\circ\in\mathbb Z\IBr_\ell(B_\theta)$.
Suppose that $\mathcal E_\ell(S,s)$ contains the other block $B'$.
Then $\mathbb Z\IBr_\ell(B')$ will have a non-zero direct
summand. However, the above basic set are zero at this component.
This is impossible by \cite{Hiss1989}. Therefore, $\mathcal E_\ell(S,s)=\Irr(B_\theta)$
and $\mathcal E(S,s)$ is a basic set of \(B_\theta\).
In particular, $l(B_\theta)=4,3,2,1$ when $W_\theta=C_2\times C_2,S_3,C_2,1$, respectively.

Note that \(N/P\) is an \(\ell'\)-group.  In each row of table \eqref{tor-eq-4}, it is easy to verify that $\theta$ extends to
$\widehat\theta\in\Irr(N_\theta/P)$. For $\rho\in\Irr(W_\theta)$, Clifford theory gives the $\ell$-defect zero characters 
\begin{equation}\label{tor-eq-7}
\varphi_\rho=\Ind_{N_\theta/P}^{N/P}\left(\widehat\theta\,{\rm Inf}_{W_\theta}^{N_\theta/P}(\rho)\right).
\end{equation}
Clearly, $(P, \varphi_\rho)$ is an $\ell$-weight of $S$.
Note that for a radical $\ell$-subgroup $P$, the $\ell$-block $b_\theta$ of $P\C_S(P)=T$ with $b_\theta^{G}=B_\theta$ by the last assertion of Lemma \ref{tor-block-input}. Also, 
$\psi_\rho(1)_\ell/\theta(1)_\ell=1=
|N_\theta: T|_\ell$, where  $\psi_\rho={\rm Inf}^{N_\theta}_{N_\theta/P}(\widehat\theta\,{\rm Inf}_{W_\theta}^{N_\theta/P}(\rho))\in\Irr(N_\theta)$ and the last equity because $W_\theta =N_\theta/T$ divides $12$ and $\ell\geq 5$.
Let $\widetilde\varphi_\rho=\Ind_{N_\theta}^N(\psi_\rho)$. Then by \cite[Construction 2.2 and Lemma 2.3]{Schulte2016}, such $(P,\widetilde\varphi_\rho)$ is a $B_\theta$-weight, and thus
\(|\cW_\ell(B_\theta)|=|\Irr(W_\theta)|=4,3,2,1\). We are done.
\end{proof}

In the subsequent subsections, we will give the extension construction for the four cases of $W_\theta$, respectively.
The relevant statements follow from the conventions of \cite[Section 4.1]{Schulte2016}.

\subsection{The case for \texorpdfstring{\(W_\theta\cong C_2\times C_2\)}{with Klein-four inertia group}}

Assume that \(q\) is odd and \(W_\theta\cong  C_2\times C_2\).  
After \(N\)-conjugacy,  we take $\theta=\theta_0^{(q+1)/2}\times1$,
$x=n_{a+b}(1)$ and $y=n_{3a+b}(1)$, where \(a+b\) and \(3a+b\) are two 
orthogonal roots. Then \(x\) and \(y\) commute.
The Tits relation gives $x^2=h_{a+b}(-1)$ and $y^2=h_{3a+b}(-1)$, and the values of  \(\theta\) on them are trivial. Then  $N_\theta=T\langle x,y\rangle$. Moreover, the four extensions of \(\theta\) to \(N_\theta\) are 
\begin{equation}\label{tor-eq-9}
\psi_{\varepsilon,\delta}(x)=\varepsilon\quad \text{and}\quad \psi_{\varepsilon,\delta}(y)=\delta,
\end{equation}
where  $\varepsilon,\delta\in\{1,-1\}$

\begin{proposition}\label{tor-involution}
Keep the notations as above. Assume that \(q\) is odd and \(W_\theta\cong  C_2\times C_2\). Then there exists an
\((\HH\times\Aut(S))_{B_\theta}\)-equivalent bijection
\[
\Omega_\theta: \IBr_\ell(B_\theta)\longrightarrow\cW_\ell(B_\theta)
\]
such that for every $\eta\in\IBr_\ell(B_\theta)$ and $[P,\varphi]=\Omega_\theta(\eta)$ satisfy the conditions
\eqref{eq-ffz-block} and \eqref{eq-ffz-twist}.
\end{proposition}

\begin{proof}
Since $W_\theta\cong C_2\times C_2$, the semsimple $\ell'$-element $s$ corresponding to $\theta$ is an involution. Note that
\(\theta\in\Irr(T_-)\), where \(T_-\) is the non-split torus. Then $\theta$ cannot be directly extended to a split Borel subgroup. Thus we consider the split Borel subgroup $B_+=T_+U$, where $T_+\cong C_{q-1}\times C_{q-1}$. We can choose an $\Out(S)$-invariant $\theta_+\in\Irr(T_+)$ with order $2$ such that its the corresponding  semisimple $\ell'$-element \(s_+\), which is 
\(S^*\)-conjugate to \(s\). Indeed, as before \cite[Lemma 4.12]{Schulte2016}, taking a short roots $\alpha$ and a long root $\beta$. Let $\kappa_+:\mathbb F_q^\times\rightarrow\{1,-1\}$
be the unique non-trivial linear character of order $2$. We take
\[
\theta_+\bigl(h_\alpha(u)h_\beta(v)\bigr)=\kappa_+(u)\kappa_+(v),
\] 
where $u,v\in \mathbb F_q^\times$. Since \(p\) is odd,
$\kappa_+(u^p)=\kappa_+(u)^p=\kappa_+(u)$, and then $\theta_+$ is $F_p$-fixed. In particular, for \(p=3\), we take the standard normalized exceptional graph automorphism \(\gamma\). 
It follows that
\[
\theta_+(\gamma(h_\alpha(u)h_\beta(v)))=\kappa_+(u^3)\kappa_+(v)
=\theta_+(h_\alpha(u)h_\beta(v)),
\]
and then $\theta_+$ is $\gamma$-fixed. Note that $\theta$ and $\theta_+$ correspond to the same Lusztig series $\mathcal E(S,s)=\mathcal E(S,s_+)$ which is also $\Out(S)$-invariant.

Note that $\Out(S)$ also stabilizes \(T_+\), \(U\), and \(B_+\). For any $t\in T_+$ and $u\in U$, we now define 
\[
\widetilde\theta_+(tu)=\theta_+(t).
\]
Then $\widetilde\theta_+=\Infl_{T_+}^{B_+}(\theta_+)\in\Irr(B_+)$.
The value of $\theta_+$ is $\pm1$, we consider the one-dimensional \(\mathbb Q[B_+]\)-module $V$ affording $\widetilde\theta_+$. 
Write $M=\Ind_{B_+}^{S}(V)$.
Since ${\bf C}:=\C_{\bf G}(s_+)$ is of type $A_1\times A_1$, 
similar to the proof of Lemma \ref{tor-full-series}, we obtain
$R_{\bf T^+}^{\bf C}(1)=1+\St_1+\St_2+\St_1\St_2$.
Together with the Jordan decomposition, we may write
$R_{\bf T^+}^{\bf G}(\theta_+)=\chi_1+\chi_2+\chi_3+\chi_4$, 
where every $\chi_i$ corresponds to one of all constituents of 
$R_{\bf T^+}^{\bf C}(1)$. For $B_+$, 
we obtain $R_{\mathbf T_+}^{\mathbf G}(\theta_+)=\Ind_{B_+}^{S}(\widetilde\theta_+)$.  Therefore, the $\mathbb C[S]$-module $M_{\mathbb C}:=\mathbb C\otimes_{\mathbb Q} M$ has four distinct simple constituents, and these constituents has multiplicity one and are labeled by the signs \((\varepsilon,\delta)\) in \eqref{tor-eq-9}. By \cite[Main theorem]{SrinivasanVinroot2020}, every $\chi_i$ is rational-valued. 

Let $e_{\widetilde\theta_+}=\frac{1}{|B_+|}\sum_{g\in B_+}\widetilde\theta_+(g^{-1})g\in\mathbb Q[B_+]$.
Then $M=\mathbb Q[S]e_{\widetilde\theta_+}$. Note that $M_{\mathbb C}$ has four distinct simple constituents with multiplicity one, and every constituent is rational-valued. So we obtain
\[
{\rm End}_{\mathbb Q[S]}(M)\cong (e_{\widetilde\theta_+}\mathbb Q[S]e_{\widetilde\theta_+})^{\rm op}\cong\mathbb Q^4.
\] 
Therefore, \(M\) is decomposed into four absolutely irreducible $\mathbb Q$-representations with multiplicity one. Moreover, these constituents $M_i(i=1,2,3,4)$ are rational-valued. 

%Then $e_{\chi_i}=\frac{\chi_i(1)}{|S|}\sum_{g\in S}\chi_i(g^{-1})g\in\mathbb Q[S]$. Write $M_i:=e_{\chi_i} M$. Then it is a \(\mathbb Q[S]\)-module. Also, $M_{\mathbb C}$ has four distinct irreducible constituents with multiplicity one, so $\mathbb C\otimes_{\mathbb Q}M_i$ is  irreducible. Thus $M_i$ is an absolutely irreducible $\mathbb Q[S]$-module and  affords $\chi_i$. Furthermore, ${\rm End}_{\mathbb Q[S]}(M_i)=\mathbb Q$.  Also, the four constituents are pairwise distinct, so ${\rm End}_{\mathbb Q[S]}(M)\cong\mathbb Q^4$.  Consequently,  \(M\) is decomposed into four absolutely irreducible rational representations with multiplicity one. Then every constituent is rational-valued. 

Note that the field automorphism $F_p$ stabilizes $B_+$  and fixes $\widetilde\theta_+$. We may define the action of $F_p$ on the tensor product $M=\mathbb Q[S]\otimes_{\mathbb Q[B_+]} V$ by $F_p\cdot (g\otimes 1)=F_p\cdot g\otimes 1$ for any $g\in S$. Restrict the action of $F_p$ on $M$ to $M_i$,  we obtain that $M_i$ is $F_p$-fixed. Also,  the Hecke algebra ${\rm End}_{\mathbb Q [S]}(M_i)\cong \mathbb Q$ has two rational generators. When \(p\ne3\), together with  \cite{HowlettLehrer1980},  this shows that the character afforded by $M_i$ has a rational-valued extension to $S\rtimes \langle F_p\rangle$. 
 
When \(p=3\). \(\gamma\) exchanges two generators of  the Hecke algebra ${\rm End}_{\mathbb Q [S]}(M_i)$, stabilizes $B_+$ and fixes $\widetilde\theta_+$.  Then  four simple
modules of $M$ have exactly the same action.  Thus, 
The two $\gamma$-fixed modules have rational-valued extensions to 
$S\rtimes\langle \gamma\rangle$.  For two $\gamma$-interchanged modules, restriction of the same rational module $M$ to
\(\langle\gamma^2\rangle=\langle F_3\rangle\) gives the required extensions to $S\rtimes \langle \gamma^2\rangle$. 
Similar to the proof of  Proposition \ref{p=3}, in the basic set of $B_\theta$, for two $\gamma$-fixed rows, Lemma \ref{lem-parity} gives  $\HH$-invariant Brauer extensions to $A$. For two $\gamma$-interchanged rows, by the same lemma, they have $\HH$-invariant Brauer extensions to $A_F:=S\rtimes \langle\gamma^2\rangle$.

We next consider the local side. All weight characters are rational-valued directly from \eqref{tor-eq-9}. When $p=3$, the root formula in \cite[Section 4.1]{Schulte2016} gives that $\gamma$ interchanges $x$ and $y$, and $\gamma^2=F_3$ and $\gamma(v_2)=v_2$, where 
$v_2=n_b(1)n_{-(2a+b)}(1)$. Using \cite[Table 2 and Lemma 4.4]{Schulte2016} and the conjugated by $n_a(1)$, we obtain 
$v_2=yx^{-1}$. Note that \((q+1)/2\) is fixed modulo \(q+1\), so
\(\theta=\theta_0^{(q+1)/2}\) is $\gamma$-fixed. Thus in \eqref{tor-eq-9}, \(\gamma\) fixes \(\psi_{1,1}\) and \(\psi_{-1,-1}\), and interchanges \(\psi_{1,-1}\) and \(\psi_{-1,1}\).
Since $x^2=h_{a+b}(-1)\in\ker(\theta)$, 
$\psi_{\varepsilon,\delta}(v_2)=\varepsilon\delta$.  If \(\varepsilon=\delta\), assigning the value \(1\) to \(\gamma\) gives a rational-valued local extension.  
If \(\varepsilon=-\delta\), the graph automorphism $\gamma$ is outside the inertia group $\N_{A_F}(P)$.  Since \(F_3^f=c_{v_2}\) which is $v_2$-conjugate action, choose a root of unity \(\zeta\) with \(\zeta^f=-1\) to extend across the subgroup $A_F$.

For \(p\ne3\), use \(F_p^f=c_{v_2}\) and choose \(\zeta\) with $\zeta^f=\varepsilon\delta$. Take \(\zeta=1\) when 
\(\varepsilon\delta=1\). Otherwise, we take \(\zeta\) of order 
\(2^{v_2(f)+1}\), so that \(\zeta^f=-1\). Use the same choice in Section \ref{p=/3}. Lemma  \ref{lem-arithmetic} shows that
\(\mathcal H_\ell\) fixes every such  root $\zeta$.  
Thus the local extensions are invariant under every mixed stabilizer.

For $p=3$ or $p\ne 3$, both the set of global and weight characters are \(\mathcal H_\ell\)-fixed. Matching these $\Out(S)$-orbits, and transporting over the orbit of the block $B_\theta$ gives the $(\HH\times \Aut(S))_{B_\theta}$-equivalent bijection. 
Finally, Lemma \ref{lem-block-adjust}, and together with the global
extensions obtained by Lemma \ref{lem-parity},  the conditions \eqref{eq-ffz-block} and \eqref{eq-ffz-twist} are satisfied. 
We are done.
\end{proof}

\subsection{The cases for  \texorpdfstring{\(W_\theta\cong S_3, C_2\)}{S3,C2} and 1 }
\begin{lemma}\label{tor-odd-inertia}
Assume that \(W_\theta=C_2\) or \(1\). Then the image of the stabilizer group of the \(W\)-orbit of \(\theta\) in \(\Out(S)\) has odd order if one of the following holds.
\begin{enumerate}
    \item[\rm (i)]  \(p\ne3\);
    \item[\rm (ii)]  \(p=3\) and \(f\) is even;
    \item[\rm (iii)] \(p=3\), \(f\) is odd and \(W_\theta=1\).
\end{enumerate}
Moreover, if \(W_\theta\cong S_3\), then \(\theta\) has order $3$
%so \(3\mid q+1\), \(p\ne3\), and \(f\) is odd;
and its outer stabilizer group has odd order.
\end{lemma}
\begin{proof}
Suppose that the outer stabilizer group has even order for $W_\theta\cong C_2,1$. Then it contains a unique involution.
When $f$ is even, we have $\theta^{F_p^{f/2}}=\theta^w$, where $w\in W$. Squaring gives $\theta^{-1}=\theta^{w^2}$. Since $(w^2)^3 = 1$, this yields $\theta=\theta^{-1}$. However, if \(p=2\), then \(T\) has odd order.  If \(p\) is odd, then \(W\) is transitive on the three non-trivial order-$2$ characters of \(T\), whose stabilizer has order $4$. Neither case has stabilizer \(C_2\) or \(1\). This is a contradiction.

If $p=3$ and $f$ is odd, then \(\Gamma^f\) interchanges the two
non-conjugate reflection classes of \(D_{12}\). This excludes
$W_\theta=C_2$. For $W_\theta=1$, every even subgroup of $\Out(S)$ contains the unique involution, so the stabilizer group has odd order. Therefore, if $f$ is odd, then we are done.

Suppose that \(W_\theta=S_3\). Then $\theta\in\Irr(T)$ corresponds to the semisimple $\ell'$-element $s$ with order $3$, where $T\cong C_{q+1}\times C_{q+1}$. So $\theta$ has order $3$ and $3|q+1$.
Then \(p\neq 3\), $p\equiv -1\pmod 3$ and $f$ is odd.
Also, the order of $\Out(S)$ is  \(f\), so the stabilizer group is naturally of odd order. We complete the proof.
\end{proof}

\begin{proposition}\label{8.5}
Keep the assumptions in Lemma \ref{tor-odd-inertia}. Then there exists an
\((\HH\times\Aut(S))_{B_\theta}\)-equivalent bijection
\[
\Omega_\theta: \IBr_\ell(B_\theta)\longrightarrow\cW_\ell(B_\theta)
\]
such that for every $\eta\in\IBr_\ell(B_\theta)$ and $[P,\varphi]=\Omega_\theta(\eta)$ satisfy the conditions
\eqref{eq-ffz-block} and \eqref{eq-ffz-twist}.
\end{proposition}
\begin{proof}
Suppose that $W_\theta=1$. Then the sets of global and weight characters are singletons. Also, complex conjugation is preserved by inversion, and both characters are real-valued. In this case, we apply directly Lemma \ref{lem-real}. 

We now consider the local side. Suppose that $W_\theta=C_2$, note that  $\theta\in\Irr(T)$, where $T\cong C_{q+1}\times C_{q+1}$. By  \cite[Corollary 4.31]{Schulte2016}, we take, up to \(W\)-conjugacy, $\theta=\theta_0^i\times\theta_0^i$ or 
$\theta=\theta_0^i\times\theta_0^{-i}$. Their stabilizer groups $N_\theta$ are generated over \(T\) by \(n_b(1)\) and \(n_{2a+b}(1)\), respectively.  Each has two extensions of \(\theta\), with representative value \(1\) or \(-1\). When $\theta=\theta_0^i\times\theta_0^i$, the six parameters are
\[
(i,i),(i,0),(0,i),(-i,-i),(0,-i),(-i,0).
\]
When $\theta=\theta_0^i\times\theta_0^{-i}$, they are
\[
(i,-i),(i,2i),(-i,i),(-2i,-i),(2i,i),(-i,-2i).
\]
In the first case, we use \(2i\ne0\). In the second case, we use
\(3i\ne0\) since this is in the \(S_3\)-case. Therefore, 
a mixed action stabilizing $B_\theta$ sends \(\theta\) to \(\theta\) or \(\theta^{-1}\). 
The two local extensions take the values $\pm1$ on the reflection representatives. Take the inverse representative \(v_2\), which commutes with these root elements, so the two sign labels are not swapped when passing from \(\theta\) to \(\theta^{-1}\). Thus the two induced weight characters are fixed individually by the stabilizer in
$\N_{A}(P)\times \HH$.

Suppose that $W_\theta\cong S_3$. In the case, let \(\dot u\) and \(\dot v\) be the standard Tits representatives for the two simple reflections in the relative Weyl group. Their squares are  two elements in $T$. Since $\theta$ has order $3$, it is trivial on these squares. Then the Tits braid relation  shows that assigning the value $1$ to \(\dot u,\dot v\) gives a canonical extension
\(\widehat\theta\) to \(N_\theta\).  A mixed action sends \(\theta\) to
\(\theta\) or \(\theta^{-1}\).  The inversion representative \(v_2\)
interchanges these two parameters and fixes the chosen relative Tits
representatives, so it carries \(\widehat\theta\) to the corresponding
canonical extension.  Tensoring with the three rational-valued characters of \(S_3\) proves that all three weight characters are fixed by their stabilizers in $\N_{A}(P)\times \HH$.

We next consider the global side. When $W_\theta=C_2$, for two characters in basic set $\mathcal{E}(S,s)$ of $B_\theta$.
By the proof of Lemma \ref{tor-full-series}, they have the distinct degrees. Similarly, when $W_\theta\cong S_3$, the three characters of  $\mathcal{E}(S,s)$  also have pairwise distinct degrees.  Therefore, in either case, any Galois or group automorphism stabilizing $B_\theta$ must fix each element in $\mathcal{E}(S,s)$, and then, by the invertibility and equivalence of the basic-set matrix, each element in $\IBr_\ell(B_\theta)$ is \((\HH\times\Aut(S))_{B_\theta}\)-invariant. 

When \(p=3\) with \(f\) odd, the exceptional graph automorphism $\gamma$ interchanges the long-root and short-root. Galois power maps preserve root length, so no mixed stabilizer of $B_\theta$ can contain that graph component. Therefore, the labelling in \eqref{tor-eq-7}, transported over
\((\mathcal H_\ell\times\Aut(S))\)-orbits of blocks, is  a
block-preserving equivalent bijection. Here, the automorphisms transport the  pair \((T,\theta)\), its maximal $B_\theta$-Brauer pair, its Lusztig series, and the local Clifford labels simultaneously. Uniqueness of maximal $B_\theta$-Brauer pairs up to \(S\)-conjugacy identifies \((\mathcal H_\ell\times\Aut(S))_{B_\theta}\)
with the stabilizer of the \(S\)-orbit of that pair $(T,\theta)$. Thus the pointwise stabilizer checks  made identify the required global and local inertia groups.

Complex conjugation sends \(s\) to \(s^{-1}\), and $s$ is \(w_0\)-conjugate to $s^{-1}$. Thus the blocks, and all global and weight
characters are real-valued.  By Lemma \ref{tor-odd-inertia}, the stabilizer group is cyclic of odd order. So $\IBr_\ell(A/S)$ has odd order. By Lemma \ref{lem-real}, the conditions \eqref{eq-ffz-block} and \eqref{eq-ffz-twist} are satisfied. We are done.
\end{proof}

\subsection{The case for characteristic three with odd field degree}

It remains to the case $p=3$, $f$ odd and the exceptional graph component belongs to its stabilizer group. 
Let \(q=3^{2m+1}\) and $f=2m+1$. Write \(\tau=\Gamma^f\).  In the normalizer extension of \(T\), \(\tau^2\) has image \(w_0=r^3\) modulo \(T\), and
\begin{equation}\label{tor-eq-17}
 \tau(r)=r^{-1},\quad \tau(s)=sr,\quad
 W=\langle r,s\mid r^6=s^2=1,\ srs=r^{-1}\rangle\cong D_{12}.
\end{equation}
If \(\theta^\tau=\theta^w\), regularity permits a stabilizing lift with
\begin{equation}
 \bar h=sr^2\tau,\quad
 \bar h(r)=r,\quad \bar h(s)=sr^3,\quad
 C_W(\bar h)=\langle r\rangle,\quad |C_W(\bar h)|=6.
 \label{tor-eq-18}
\end{equation}
The two possibilities \(sr^2\tau,sr^5\tau\) are \(W\)-conjugate.

\begin{lemma}\label{tor-graph-cohomology}
The preimage of \(\langle\bar h\rangle\) over \(T\) has an involutory complement. Moreover, any two involutory lifts are \(N\)-conjugate.
\end{lemma}

\begin{proof}
On the root lattice, we take $s=\left(\begin{smallmatrix}-1&3\\0&1\end{smallmatrix}\right)$,
$t=\left(\begin{smallmatrix}1&0\\1&-1\end{smallmatrix}\right)$,
$r=st$ and $M=\left(\begin{smallmatrix}0&3\\1&0\end{smallmatrix}\right)$.
The action in \eqref{tor-eq-18} is represented on \(T\) by
$A=3^m\left(\begin{smallmatrix}-3&6\\-2&3\end{smallmatrix}\right)$
and $A^2=-qI_2$. Since \(q\equiv3\pmod8\), \(T_2\cong C_4\times C_4\). Also, \(A\equiv\pm A_0\pmod 4\), where $A_0=\left(\begin{smallmatrix}1&2\\2&3\end{smallmatrix}\right)$,
$\ker(1-A)=\operatorname{im}(1+A)=2T_2$ and $\ker(1+A)=\operatorname{im}(1-A)=2T_2$. Thus 
\(H^1(\langle\bar h\rangle,T_2)=H^2(\langle\bar h\rangle,T_2)=0\). The same holds on the odd part by averaging.  So 
\[
H^1(\langle\bar h\rangle,T)=H^2(\langle\bar h\rangle,T)=0.
\]
The \(H^2\)-vanishing yields an involutory lift \(h\), and the
\(H^1\)-vanishing makes all such lifts \(T\)-conjugate.  Combining this
with the two \(W\)-conjugate choices in \eqref{tor-eq-18} proves the claim.
\end{proof}

\begin{proposition}\label{8.7}
Keep the notations and assumptions as above.  Then there exists an
\((\HH\times\Aut(S))_{B_\theta}\)-equivalent bijection
\[
\Omega_\theta: \IBr_\ell(B_\theta)\longrightarrow\cW_\ell(B_\theta)
\]
such that for every $\eta\in\IBr_\ell(B_\theta)$ and $[P,\varphi]=\Omega_\theta(\eta)$ satisfy the conditions
\eqref{eq-ffz-block} and \eqref{eq-ffz-twist}.
\end{proposition}
\begin{proof}
Let \(K=N\langle h\rangle\) and \(I=T\langle h\rangle\). Since \(\theta\) is $h$-fixed, we extend \(\theta\) to $I$ by \(\widehat\theta(h)=1\). We now define
\[
\widehat\varphi=\Ind_I^K(\widehat\theta).
\]
Then \(\widehat\varphi|_N=\Ind_T^N(\theta)\).
Since \(\theta\) is regular, that is, $W_\theta=1$,  and the right-hand side is irreducible, \(\widehat\varphi\) is an extension of  $\varphi:=\Ind_T^N(\theta)$. Moreover, 
\[\widehat\varphi(h)=6.\]
Indeed, these six cosets contribute exactly by \eqref{tor-eq-18}, and each contribution is $1$ because the corresponding conjugate of \(h\) is \(T\)-conjugate to \(h\) by Lemma \ref{tor-graph-cohomology}. Another extension is to multiply it by a non-trivial linear character of \(K/N\cong C_2\), which takes the value \(-6\) on \(h\). Therefore, there exists a unique extension $\widehat\varphi$ such that $\widehat\varphi(h)=6$. Moreover, $\widehat\varphi$ is real-valued because its complex conjugate is still an extension of the real-valued character $\Ind_T^N(\theta)$, and still takes the value \(6\) on \(h\).
By uniqueness, it coincides with the original extension. The other extension is also real-valued.

If \((\sigma,g)\in\HH\times\Aut(S)\) fixes the $B_\theta$-weight, then \(g\) normalizes \(T\) and \(N\).  Since $A/S$ is abelian,
\(g^{-1}hgh^{-1}\in N\), hence \(g^{-1}hg\in K\).  It is
\(N\)-conjugate to \(h\) by Lemma \ref{tor-graph-cohomology}, so the mixed transform of \(\widehat\varphi\) has value \(\sigma(6)=6\) at \(h\). The choice of $\widehat\varphi$ proves the invariance under the mixed stabilizer.

The local involution \(h\) is \(S\)-conjugate to the standard exceptional graph involution \(\tau=\Gamma^f\).  To see this, write \(h=x\tau\) with \(x\in S\). The equality \(h^2=1\) and the fact that \(S\) is centerless give \(x\tau(x)=1\) in \(S\). 
For the Steinberg endomorphism \(\tau\), Lang theorem gives \(x=g^{-1}\tau(g)\), where $g\in\bf G$. 
Since \(\tau^2=F_q\), it follows that $ g^{-1}F_q(g)=x\tau(x)=1 $.
Then \(g\in S=\mathbf G^{F_q}\) and \(h=g^{-1}\tau g\). 
Therefore, a character value selected at \(h\) is
exactly the corresponding value at Brunat's standard outer class in \cite{Brunat2007}. \cite[Section~5.5, equation~(12), p.~1009]{Brunat2007} shows that  the \((q-3)/6\) characters are all $\tau$-stable irreducible characters of degree $(q-1)(q^2-q+1)(q^3-1)$,  and \cite[Section~5.5, Table~11]{Brunat2007} gives the positive value $(q-1)(q^2-q+1)$ at the exceptional outer involution $(1,\tau)$.

As in the local extension $\widehat\varphi$, we can choose the unique global extension among the two extensions differing by a sign. Its positive value proves that it is real-valued and invariant under the associated mixed stabilizer. Also, there is the unique ordinary character \(\chi\) in the basic set, so the  corresponding Brauer character $\eta$ has a real-valued
extension $\widehat\eta$ to $S\rtimes\langle\tau\rangle$. 

Let \(A\) be the stabilizer of $\eta$ in $S\rtimes\langle\Gamma\rangle$ and \(L=\N_A(P)_\varphi\) be the
corresponding local stabilizer. Note that 
\(K=N\langle h\rangle\) is normal in \(L\) because $K/N\cong \langle h\rangle$ is the unique subgroup of order $2$ in the cyclic group \(L/N\).  Therefore, \(L/K\) is cyclic of odd order.  Likewise the
global extension $\widehat\eta\in\IBr_\ell(S\rtimes \langle\tau\rangle)$, whose quotient in \(A\) is cyclic with odd 
order. 

Extend the global character $\eta$ and weight character $\varphi$ across these corresponding odd quotient groups by their unique real-valued extensions $\widehat\eta$ and $\widehat\varphi$. Since any mixed automorphism preserves real-valued and the already selected positive valued, the uniqueness shows that both extensions are invariant under every mixed stabilizer. Therefore,  these characters are real-valued and invariant at their mixed stabilizers. Finally, by Lemma \ref{lem-block-adjust},
we obtain the conditions \eqref{eq-ffz-block} and \eqref{eq-ffz-twist}. We are done.
\end{proof}

\section{\texorpdfstring{Proof of  Theorem \ref{thm-target}}{Proof of  Theorem A}}\label{sec-conclusion}
\begin{proof}[Proof of Theorem~\ref{thm-target}]
Let $S=G_2(q)$ with  \(q=p^f\) and $p$ a prime. Let \(\ell\) divide the order \(|S|\). If \(\ell=p\), then we apply \cite[Theorem 1.6]{FFZ2026}. Thus we assume that \(\ell\ne p\). All $\ell$-blocks $B$ with cyclic defect group are handled by Proposition~\ref{prop-cyclic}. So we next assume that all $\ell$-blocks $B$ have no cyclic defect group.

For the prime \(\ell\in\{2,3\}\), the principal $\ell$-block and all non-principal $\ell$-blocks with non-cyclic defect group are handled by Propositions \ref{l=2}, \ref{prop-mod-principal-three},
\ref{prop-mod-three-nonprincipal-minus} and \ref{prop-mod-three-nonprincipal}.
Let now \(\ell\geq5\). Then the factorization of the group order shows that \(\ell\) divides one of \(q-1,q+1,\Phi_3(q),\Phi_6(q)\).
If it divides \(\Phi_3(q)\Phi_6(q)\), then a Sylow \(\ell\)-subgroup is cyclic. So  we apply \cite[Corollary~9.2]{FFZ2026}.
For \(\ell\mid q-1\), the case is dealt with Proposition \ref{prop-mod-split}.
For \(\ell\mid q+1\), use Propositions \ref{7.3} and \ref{p=3} for the principal $\ell$-block, and use Propositions \ref{tor-involution}, \ref{8.5} and \ref{8.7} for the non-principal $\ell$-blocks. 

In each case, these constructions give an
\((\HH\times\Aut(S))_B\)-equivalent bijection between $\IBr_\ell(B)$ and  $\cW_\ell(B)$. The constructions on stable unions of these blocks $B$ combine to a  block-preserving \((\HH\times\Aut(S))\)-equivalent bijection between  
\(\IBr_\ell(S)\) and $\cW_\ell(S)$. For every matched pair such that Proposition \ref{criterion} holds. We complete the proof.
\end{proof}

\bigskip\noindent\textbf{\large Acknowledgments.}\
AI tools were used for mathematical exploration and editorial assistance. The author is responsible for the contents of this paper.

\bibliographystyle{abbrv}
\bibliography{G2_BNAW_references}

\bigskip
{\footnotesize School of Mathematics and Statistics, Central China Normal University, Wuhan 430079, China

Email address: qianhuzhou@mails.ccnu.edu.cn
}
\end{document}